\documentclass{article}

\usepackage[T1]{fontenc}
\usepackage[utf8]{inputenc}
\usepackage[a4paper,margin=1.05in]{geometry}
\usepackage{amsmath,amssymb,amsthm}
\usepackage{enumitem}
\usepackage{graphicx}
\usepackage[hidelinks]{hyperref}

\graphicspath{{figures/}}
\hypersetup{
  pdftitle={Proximal Limit Sets of Large Quasiperfect Coxeter Polytopes},
  pdfauthor={Yongho Seo},
  pdfsubject={Coxeter groups and Hilbert geometry; MSC 2020: Primary 22E40; Secondary 20F55},
  pdfkeywords={Coxeter polytope, Hilbert geometry, proximal limit set, projective reflection group}
}

\numberwithin{equation}{section}

\newtheoremstyle{extrabolddef}
  {\topsep}
  {\topsep}
  {\normalfont}
  {}
  {\bfseries\boldmath}
  {.}
  { }
  {\thmname{#1}\thmnumber{ #2}\thmnote{ (#3)}}

\newtheorem{theorem}{Theorem}[section]
\newtheorem{lemma}[theorem]{Lemma}
\newtheorem{proposition}[theorem]{Proposition}
\newtheorem{corollary}[theorem]{Corollary}

\theoremstyle{extrabolddef}
\newtheorem{definition}[theorem]{Definition}
\newtheorem{question}[theorem]{Question}
\newtheorem{remark}[theorem]{Remark}

\DeclareMathOperator{\Int}{int}
\DeclareMathOperator{\Conv}{Conv}
\DeclareMathOperator{\Ext}{Ext}
\DeclareMathOperator{\Star}{Star}
\DeclareMathOperator{\Stab}{Stab}
\DeclareMathOperator{\Aut}{Aut}
\DeclareMathOperator{\StrExt}{StrExt}
\DeclareMathOperator{\Round}{Round}

\newcommand{\PP}{\mathbb P}
\newcommand{\SLpm}{\mathrm{SL}^{\pm}}

\title{Proximal Limit Sets of Large Quasiperfect Coxeter Polytopes}
\author{Yongho Seo\\
{\small{Department of Mathematical Sciences, KAIST}}\\
{\small{\href{mailto:seojm8@kaist.ac.kr}{\texttt{seojm8@kaist.ac.kr}}}}}
\date{}

\begin{document}

\maketitle

\begin{abstract}
	A Coxeter \(d\)-polytope \(P\) of negative type, where \(d\geq2\), determines a discrete group \(\Gamma\) generated by its facet reflections and a properly convex Vinberg domain \(\Omega\).
	The proximal limit set \(\Lambda_\Gamma\subset\partial\Omega\) is the closure in projective space of the attracting fixed points of proximal elements of \(\Gamma\).
	We prove that \(\Lambda_\Gamma=\partial\Omega\) if and only if \(P\) is large and quasiperfect, as conjectured by Fl\'echelles and Hwang.
	For nonperfect quasiperfect \(P\) in dimensions at least three, we construct a cocompact truncation of \(\Omega\) using Marquis's invariant ellipsoids.
	We remove a \(\Gamma\)-equivariant family of pairwise disjoint open ellipsoids so that \(\Gamma\) acts cocompactly on the remaining set.
	Using Blayac's boundary lemmas, we prove an orbit closure criterion and apply it to this truncation when \(P\) is large.
\end{abstract}



\begingroup
\setlength{\baselineskip}{11pt}
\tableofcontents
\endgroup

\section{Introduction}
Let \(V\) be a real vector space of dimension \(d+1\), where \(d\geq2\), and denote by \(\PP(V)\) the associated real projective space.
A \emph{projective polytope} in \(\PP(V)\) is a compact convex subset with nonempty interior that is a finite intersection of closed half-spaces in some affine chart of \(\PP(V)\).
Let \(P\) be a projective polytope.
A \emph{facet} of \(P\) is an open face of codimension one.
We denote the set of facets of \(P\) by \(S\).
Set \(\SLpm(V) := \{g \in \operatorname{GL}(V) : \det g = \pm 1\}\).
A \emph{projective reflection} of \(\PP(V)\) is an element of order two in \(\SLpm(V)\) that fixes a hyperplane of \(V\) pointwise.

A real matrix \(C=(c_{st})_{s,t\in S}\) is a \emph{Cartan matrix} if \(c_{ss}=2\) for every \(s\in S\) and, for all distinct \(s,t\in S\),
\[
c_{st}\leq0,\qquad
c_{st}=0\Longleftrightarrow c_{ts}=0,\qquad
c_{st}c_{ts}\in
\{4\cos^2(\pi/m):m=2,3,\ldots\}\cup[4,\infty).
\]
For distinct \(s,t\in S\), set \(m_{st}=m\) if \(c_{st}c_{ts}=4\cos^2(\pi/m)\) for an integer \(m\geq2\).
Set \(m_{st}=\infty\) if \(c_{st}c_{ts}\geq4\).
The associated \emph{Coxeter group} is
\[
W_C:=
\left\langle S\ \middle|\
s^2=1\ (s\in S),\quad
(st)^{m_{st}}=1\ (s\ne t,\ m_{st}<\infty)
\right\rangle.
\]
The \emph{Coxeter diagram} of \(W_C\) has vertex set \(S\), with an edge joining distinct \(s,t\in S\) if and only if \(m_{st}\geq3\).
We call \(C\) and \(W_C\) \emph{irreducible} if this diagram is connected.
For each connected component, we call the subgroup generated by its vertices an \emph{irreducible factor} of \(W_C\).
If we order \(S\) by connected component, then \(C\) is block diagonal.
We call its diagonal blocks the \emph{irreducible blocks} of \(C\).

A \emph{Coxeter polytope structure} on \(P\) consists of pairs \((\alpha_s,v_s)\in V^*\times V\), indexed by \(s\in S\), satisfying the following two conditions:
\begin{enumerate}[label=\textup{(\arabic*)},leftmargin=*,itemsep=0.2ex]
	\item The matrix \(C_P:=(\alpha_s(v_t))_{s,t\in S}\) is a Cartan matrix on \(S\).
	\item The convex cone
	\[
	\Delta_P:=\bigcap_{s\in S}\{x\in V:\alpha_s(x)\leq0\}
	\]
	is a lift of \(P\), meaning that \(\PP(\Delta_P\setminus\{0\})=P\).
\end{enumerate}
A projective polytope equipped with such a structure is called a \emph{Coxeter polytope}, and we write \(W_P:=W_{C_P}\) for its associated Coxeter group.
For each \(s\in S\), define
\[
\sigma_s(x):=x-\alpha_s(x)v_s
\qquad(x\in V).
\]
Since \(\alpha_s(v_s)=2\), each \(\sigma_s\) is a projective reflection fixing the hyperplane \(\ker\alpha_s\) pointwise.
The \emph{reflection group} of \(P\) is the subgroup \(\Gamma:=\langle\sigma_s:s\in S\rangle\) of \(\SLpm(V)\).
By Vinberg~\cite[Theorems~1--2]{Vin71}, \(\Gamma\) is discrete and the assignment \(s\mapsto\sigma_s\) extends to an isomorphism \(W_P\to\Gamma\).

The \emph{Vinberg domain} of \(P\) is
\[
\Omega:=\Int\left(\bigcup_{\gamma\in\Gamma}\gamma P\right).
\]
A convex cone \(\mathcal C\subset V\) is \emph{sharp} if it contains no affine line.
A \emph{properly convex domain} is a nonempty open subset of \(\PP(V)\) that is the projectivization of a sharp convex cone.
For an irreducible Cartan matrix \(C\), let \(r\) denote the spectral radius of \(2I-C\).
We define the \emph{Perron-Frobenius eigenvalue} of \(C\) by \(\lambda_C:=2-r\).
We say that \(C\) has \emph{positive}, \emph{zero}, or \emph{negative type} according as \(\lambda_C\) is positive, zero, or negative.
For a reducible Cartan matrix, we define each type by requiring all its irreducible blocks to have that type.
We assign the same type to \(P\) as to \(C_P\).
By Vinberg~\cite[Proposition~25]{Vin71}, \(\Omega\) is properly convex if and only if \(P\) has negative type.
We assume that \(P\) has negative type.
The group \(\Gamma\) acts properly discontinuously on \(\Omega\) by Marquis~\cite[Theorem~2.2(3)]{Mar17}.

An element \(g\in\Gamma\) is \emph{proximal} if it has a real eigenvalue of algebraic multiplicity one whose modulus exceeds that of every other eigenvalue.
The corresponding eigenline represents the attracting fixed point of \(g\) in \(\PP(V)\).
The \emph{proximal limit set} \(\Lambda_\Gamma\) is the closure in \(\PP(V)\) of the attracting fixed points of the proximal elements of \(\Gamma\).
It is a closed \(\Gamma\)-invariant subset of \(\partial\Omega\).

If \(\Gamma\) preserves no nonzero proper linear subspace of \(V\), then \(\Lambda_\Gamma\) is nonempty by Benoist~\cite[Proposition~3.1(1) and Lemma~2.5(2b)]{Ben00}.
Under the same hypothesis, \(\Lambda_\Gamma\) is contained in the closure of every \(\Gamma\)-orbit in \(\PP(V)\).
For such \(\Gamma\), \(\Lambda_\Gamma=\partial\Omega\) if and only if every \(\Gamma\)-orbit in \(\partial\Omega\) is dense.

The equality \(\Lambda_\Gamma=\partial\Omega\) means that every boundary point is a limit of attracting fixed points of proximal elements of \(\Gamma\).
If \(\partial\Omega\) contains a nondegenerate segment, then the equality requires every point in its relative interior to be a limit of such fixed points.

\begin{question}\label{ques:full-limit-set}
	Let \(P\subset\PP(V)\) be a Coxeter \(d\)-polytope of negative type, where \(d\geq2\).
	Let \(\Gamma\) and \(\Omega\) be its reflection group and Vinberg domain, respectively.
	For which \(P\) does \(\Lambda_\Gamma=\partial\Omega\) hold?
\end{question}

An irreducible Coxeter group is \emph{large} if it has a finite-index subgroup admitting a surjection onto a nonabelian free group.
Following Fl\'echelles and Hwang~\cite[Section~3.1]{FH26}, we call a reducible Coxeter group large if each of its irreducible factors is large.
We call \(P\) \emph{large} if \(W_P\) is large.
For a vertex \(p\) of \(P\), the projective lines through \(p\) form a projective space of dimension \(d-1\).
The \emph{link} \(P_p\) of \(P\) at \(p\) is the polytope in this space consisting of the lines that meet \(P\setminus\{p\}\).
By Marquis~\cite[Section~3.1]{Mar17}, the reflections \(\sigma_s\) with \(p\in\PP(\ker\alpha_s)\) induce a Coxeter polytope structure on \(P_p\).
We say that \(p\) is \emph{elliptic} if the Cartan matrix of \(P_p\) has positive type, and \emph{parabolic} if that matrix has zero type and rank \(d-1\).
Finally, \(P\) is called \emph{perfect} if every vertex of \(P\) is elliptic, and \emph{quasiperfect} if every vertex of \(P\) is either elliptic or parabolic.

By Vinberg's theorem, as stated by Marquis~\cite[Theorem~6.1]{Mar17}, \(P\) is perfect if and only if \(\Gamma\backslash\Omega\) is compact.
More recently, Fl\'echelles and Hwang~\cite[Theorem~1.1]{FH26} proved that \(P\) is quasiperfect if and only if \(\Gamma\backslash\Omega\) has finite Hilbert volume.

For large perfect \(P\), the equality \(\Lambda_\Gamma=\partial\Omega\) follows from results of Blayac~\cite[Corollary~1.4]{Bla24} and Marquis~\cite[proof of Theorem~7.4]{Mar17}.
For large quasiperfect \(P\) with \(d=2\), we obtain \(\Lambda_\Gamma=\partial\Omega\) by applying Marquis~\cite[Theorem~6.14]{Mar12} to \(\Gamma\cap\mathrm{SL}(V)\).
Since \(P\) is large, this subgroup is not virtually abelian, as required by Marquis's theorem.

Marquis~\cite[proof of Theorem~8.2, p.~865]{Mar17} proved that \(\Omega=\Int\Conv(\Lambda_\Gamma)\) for every quasiperfect \(P\) of dimension \(d\geq2\).
This equality alone does not imply that \(\Lambda_\Gamma=\partial\Omega\).
Indeed, taking the convex hull of \(\Lambda_\Gamma\) may add points in the relative interiors of segments contained in \(\partial\Omega\).

Fl\'echelles and Hwang~\cite[Corollary~7.5]{FH26} stated that if \(\Lambda_\Gamma=\partial\Omega\), then \(P\) is large and quasiperfect.
They conjectured the converse~\cite[Conjecture~7.6]{FH26}.

For \(d\geq2\), we give a direct proof of the implication stated in Corollary~7.5.
The restriction \(d\geq2\) is necessary for this implication (see Remark~\ref{rem:dimension-one}).
To prove the converse, it remains to consider large quasiperfect \(P\) for which \(d\geq3\) and \(\Gamma\backslash\Omega\) is noncompact.
We prove that \(\Lambda_\Gamma=\partial\Omega\) in this case even when \(\partial\Omega\) contains nondegenerate segments.
The following theorem answers Question~\ref{ques:full-limit-set}.

\begin{theorem}\label{thm:main}
	Let \(P\subset\PP(V)\) be a Coxeter \(d\)-polytope of negative type, where \(d\geq2\).
	Let \(\Gamma\) and \(\Omega\) be its reflection group and Vinberg domain, respectively.
	Then
	\[
	\Lambda_\Gamma=\partial\Omega
	\quad\Longleftrightarrow\quad
	P\text{ is large and quasiperfect}.
	\]
\end{theorem}

We prove the forward implication in Section~\ref{subsec:necessity}.
For the converse, we first treat the perfect case in Section~\ref{subsec:perfect-case}.

By Marquis~\cite[Proposition~4.7]{Mar17}, the stabilizer of each parabolic vertex preserves an ellipsoid in \(\Omega\).
In the nonperfect case, we construct a cocompact truncation from these ellipsoids.
We choose the ellipsoids so that their distinct \(\Gamma\)-translates are pairwise disjoint.
The group \(\Gamma\) acts cocompactly on the complement in \(\Omega\) of the union of these translates.

We prove an orbit closure criterion using limits of linear lifts and the boundary lemmas of Blayac~\cite[Lemmas~4.1 and~4.3]{Bla24}.
In the nonperfect case, \(P\) has a parabolic vertex \(p\).
By Marquis~\cite[Proposition~4.7(1) and~(4)]{Mar17}, such a vertex is strongly extremal and belongs to \(\Lambda_\Gamma\).
Using the cocompact truncation, we apply this criterion to the orbit of \(p\) and obtain \(\overline{\Gamma p}=\Lambda_\Gamma=\partial\Omega\).

Fl\'echelles and Hwang~\cite[Conjecture~7.7]{FH26} also conjectured that the extremal points of \(\overline\Omega\) are dense in \(\partial\Omega\) whenever \(P\) is quasiperfect and \(W_P\) is not affine of type \(\widetilde A_d\).
Under these hypotheses, we prove that the strongly extremal points form a dense \(G_\delta\) subset of \(\partial\Omega\) (see Section~\ref{subsec:boundary-dynamics}).

The remainder of the paper is organized as follows.
Section~\ref{sec:preliminaries} collects preliminaries on convex projective geometry and Coxeter polytopes.
In Section~\ref{sec:full-limit-set}, we prove Theorem~\ref{thm:main} and discuss boundary dynamics.

{\textbf{Acknowledgements.}
	This work was carried out during the author's doctoral studies at KAIST.
	The author thanks his advisor, Suhyoung Choi, for his guidance and encouragement.
	The author also thanks Seunghoon Hwang for his helpful comments on an earlier draft of this paper and for sharing an excerpt from his doctoral thesis.

	This research was supported by the Basic Science Research Program through the National Research Foundation of Korea (NRF) funded by the Ministry of Science and ICT (No. RS-2022-NR070529).
}

{\textbf{Use of AI tools.}
	OpenAI's GPT-5.6 Pro produced an initial solution to the main problem of this paper in response to the author's prompt.
	The arguments were subsequently refined through continued interaction between the author and the model.
	OpenAI's GPT-6.1 Sol was used to improve the language and readability of the manuscript, with additional editing assistance from Google's Gemini 4 Hydrogen.
	Figure~\ref{fig:cocompact-truncation} was generated using OpenAI's GPT-6.1 Sol and subsequently edited by the author.
	The author has independently verified the mathematical arguments and takes full responsibility for the manuscript.
}

\section{Preliminaries}\label{sec:preliminaries}

In this section, we collect the definitions and preliminary results used in the proofs.
We follow the terminology and conventions of Fl\'echelles and Hwang~\cite{FH26}.
We begin with the Hilbert metric and basic boundary geometry in Section~\ref{subsec:convex-preliminaries}.
In Section~\ref{subsec:linear-lifts}, we prove a convergence lemma for linear lifts of projective automorphisms.
In Section~\ref{subsec:limit-set-preliminaries}, we give a sufficient condition for the proximal limit set to equal the closure of the extremal boundary points.
Coxeter polytopes and their Vinberg domains are introduced in Section~\ref{subsec:coxeter-preliminaries}.
Finally, in Section~\ref{subsec:cusp-inputs}, we recall results on parabolic vertex stabilizers and the ellipsoids they preserve.

\subsection{Boundary geometry and the Hilbert metric}\label{subsec:convex-preliminaries}

\begin{definition}\label{def:properly-convex}
	A subset \(\mathcal C\subset V\) is a \emph{cone} if \(t\mathcal C=\mathcal C\) for every \(t>0\).
	A convex cone is \emph{sharp} if it contains no affine line.
	A subset \(D\subset\PP(V)\) is \emph{convex} if it is the projectivization of a convex cone in \(V\).
	The set \(D\) is \emph{properly convex} if it is the projectivization of a sharp convex cone.
	A \emph{properly convex domain} is a nonempty open properly convex subset of \(\PP(V)\).
\end{definition}

Let \(\Omega\subset\PP(V)\) be a properly convex domain and put \(K=\overline\Omega\).
Since \(\Omega\) is properly convex, we may choose an affine chart containing \(K\).
We identify this chart with \(\mathbb R^d\) equipped with the Euclidean norm \(\|\cdot\|\).
We take segments in this chart and denote the convex hull of \(A\subset K\) by \(\Conv(A)\).

We write \(\SLpm(V):=\{g\in\operatorname{GL}(V):\det g=\pm1\}\).
For \(u\in V\setminus\{0\}\), let \([u]\) denote the point of \(\PP(V)\) represented by \(u\).
We use the same symbol for an element \(g\in\SLpm(V)\) and its projective action \([u]\mapsto[gu]\).

We define the \emph{automorphism group} of \(\Omega\) by
\[
\Aut(\Omega):=\{g\in\SLpm(V):g\mathcal C_\Omega=\mathcal C_\Omega\},
\]
where \(\mathcal C_\Omega\subset V\) is a sharp open convex cone lifting \(\Omega\).

A discrete subgroup \(\Gamma<\Aut(\Omega)\) \emph{divides} \(\Omega\) if it acts properly discontinuously and cocompactly on \(\Omega\).
The domain \(\Omega\) is \emph{divisible} if some discrete subgroup of \(\Aut(\Omega)\) divides it.

We call \(\Omega\) \emph{irreducible} if it admits no decomposition of the form
\[
V=V_1\oplus V_2,
\qquad
\Omega=\PP(\mathcal C_1+\mathcal C_2),
\]
where \(V_1\) and \(V_2\) are nonzero subspaces of \(V\) and each \(\mathcal C_i\) is a sharp open convex cone in \(V_i\).
Following Zimmer~\cite[Section~1]{Zim23}, we call \(\Omega\) \emph{symmetric} if a semisimple Lie subgroup of \(\Aut(\Omega)\) acts transitively on \(\Omega\).

For distinct \(x,y\in\Omega\), let \(a,b\in\partial\Omega\) be the endpoints of the chord through \(x\) and \(y\), in the order \(a,x,y,b\).
The Hilbert metric \(d_\Omega\) is defined by
\[
d_\Omega(x,y)=\frac12\log
\frac{\|b-x\|\,\|a-y\|}{\|a-x\|\,\|b-y\|},
\qquad d_\Omega(x,x)=0.
\]
The Hilbert metric is proper and induces the usual topology on \(\Omega\).
The group \(\Aut(\Omega)\) acts on \((\Omega,d_\Omega)\) by isometries.

The \emph{open face} \(F_K(x)\) of \(x\in K\) consists of \(x\) and the points \(y\ne x\) for which some segment in \(K\) contains both \(x\) and \(y\) in its relative interior.
The open faces form a partition of \(K\).
Each open face is a properly convex domain in its projective span.
If \(x\in\Omega\), then \(F_K(x)=\Omega\).

Following Blayac~\cite[Section~2.3]{Bla24}, we extend \(d_\Omega\) to \(K\) and denote the extension by \(d_{\overline\Omega}\).
On each open face of positive dimension, \(d_{\overline\Omega}\) is the Hilbert metric of that face.
Two points in different open faces have infinite distance.
The function \(d_{\overline\Omega}\) is lower semicontinuous on \(K\times K\) (see Blayac~\cite[Fact~2.1]{Bla24}).

For \(x\in K\) and \(r>0\), we define the \emph{open ball} and \emph{closed ball} for \(d_{\overline\Omega}\) by
\[
\begin{aligned}
	B_{\overline\Omega}(x,r)
	&=\{y\in K:d_{\overline\Omega}(x,y)<r\},\\
	\overline B_{\overline\Omega}(x,r)
	&=\{y\in K:d_{\overline\Omega}(x,y)\le r\}.
\end{aligned}
\]
For \(A\subset K\) and \(r>0\), we define the \emph{uniform \(r\)-neighborhood} of \(A\) by
\[
\overline B_{\overline\Omega}(A,r)
=\bigcup_{x\in A}\overline B_{\overline\Omega}(x,r).
\]

A \emph{supporting hyperplane} at \(x\in\partial\Omega\) is a projective hyperplane through \(x\) disjoint from \(\Omega\).

\begin{definition}\label{def:boundary-points}
	A point \(x\in K\) is \emph{extremal} if \(F_K(x)=\{x\}\).
	A point \(x\in\partial\Omega\) is \emph{strongly extremal} if \((x,y)\subset\Omega\) for every \(y\in\partial\Omega\setminus\{x\}\).
	A point \(x\in\partial\Omega\) is \emph{round} if it is strongly extremal and has a unique supporting hyperplane.
	We denote the sets of extremal, strongly extremal and round points by \(\Ext(K)\), \(\StrExt(K)\), and \(\Round(K)\), respectively.
\end{definition}

For distinct \(x,y\in K\), either \((x,y)\subset\Omega\) or \([x,y]\subset\partial\Omega\).
Indeed, suppose that \(z\in(x,y)\cap\partial\Omega\) and let \(H\) be a supporting hyperplane at \(z\).
Since \(K\) lies on one side of \(H\) in the chosen affine chart, both \(x\) and \(y\) lie in \(H\).
Hence \([x,y]\subset H\cap K\subset\partial\Omega\).
Thus a point \(x\in\partial\Omega\) is strongly extremal if and only if it belongs to no nondegenerate segment contained in \(\partial\Omega\).
In particular, every strongly extremal point is extremal.

\begin{lemma}\label{lem:boundary-gdelta}
	Let \(\Omega\subset\PP(V)\) be a properly convex domain and put \(K=\overline\Omega\).
	The set \(\StrExt(K)\) is a \(G_\delta\) subset of \(\partial\Omega\).
\end{lemma}

\begin{proof}
	For each integer \(m\ge1\), set
	\[
	E_m=\left\{(x,y)\in\partial\Omega\times\partial\Omega:
	\|x-y\|\ge\frac1m,\ [x,y]\subset\partial\Omega\right\}.
	\]
	For \(x,y\in\partial\Omega\), we have \([x,y]\subset\partial\Omega\) if and only if \((x+y)/2\in\partial\Omega\).
	The maps \((x,y)\mapsto\|x-y\|\) and \((x,y)\mapsto(x+y)/2\) are continuous.
	Hence \(E_m\) is closed in \(\partial\Omega\times\partial\Omega\) and therefore compact.

	Let \(\pi_1:\partial\Omega\times\partial\Omega\to\partial\Omega\) be the projection onto the first factor.
	Since \(\pi_1\) is continuous, each \(\pi_1(E_m)\) is compact and hence closed in \(\partial\Omega\).
	A point \(x\in\partial\Omega\) is not strongly extremal if and only if it is an endpoint of a nondegenerate segment contained in \(\partial\Omega\).
	Consequently,
	\[
	\partial\Omega\setminus\StrExt(K)
	=\bigcup_{m=1}^{\infty}\pi_1(E_m).
	\]
	Thus \(\StrExt(K)\) is a \(G_\delta\) subset of \(\partial\Omega\).
\end{proof}

\subsection{Limits of linear lifts}\label{subsec:linear-lifts}

Recall that \(\mathcal C_\Omega\subset V\) is a sharp open convex cone lifting \(\Omega\).
Its closure in \(V\) satisfies
\[
\PP(\overline{\mathcal C_\Omega}\setminus\{0\})=K.
\]
Write the affine chart chosen in Section~\ref{subsec:convex-preliminaries} as \(\PP(V)\setminus\PP(\ker\ell_0)\) for some nonzero \(\ell_0\in V^*\).
Since this chart contains \(K\) and \(\mathcal C_\Omega\) is connected, we may choose the sign of \(\ell_0\) so that it is strictly positive on \(\overline{\mathcal C_\Omega}\setminus\{0\}\).
In particular,
\[
\overline{\mathcal C_\Omega}\cap(-\overline{\mathcal C_\Omega})=\{0\}.
\]

Set \(\Sigma=\{u\in\overline{\mathcal C_\Omega}:\ell_0(u)=1\}\).
The map \(u\mapsto[u]\) is a homeomorphism from \(\Sigma\) onto \(K\) with inverse \([v]\mapsto v/\ell_0(v)\).
Thus \(\Sigma\) is compact.
For \(x\in K\), the unique vector \(u\in\Sigma\) with \([u]=x\) is called the \emph{normalized lift} of \(x\).

For \(T\in\operatorname{End}(V)\setminus\{0\}\), let \([T]\) denote its class in \(\PP(\operatorname{End}(V))\).
We also write \([T]\) for the induced map
\[
\PP(V)\setminus\PP(\ker T)\longrightarrow\PP(V),
\qquad [u]\longmapsto[Tu].
\]
For \(g\in\Aut(\Omega)\), we call \(T\in\operatorname{GL}(V)\) a \emph{positive lift} of \(g\) if \([T]=[g]\) and \(T(\mathcal C_\Omega)=\mathcal C_\Omega\).
Equivalently, \(T=cg\) for some \(c>0\).

\begin{lemma}\label{lem:normal}
	Let \(\Omega\subset\PP(V)\) be a properly convex domain and put \(K=\overline\Omega\).
	Let \(\mathcal C_\Omega\subset V\) be a sharp open convex cone lifting \(\Omega\).
	Let \((w_n)\) be a sequence in a compact subset \(W\) of \(\mathcal C_\Omega\).
	Suppose that \((T_n)\) is a sequence in \(\operatorname{GL}(V)\) such that
	\[
	T_n(\mathcal C_\Omega)=\mathcal C_\Omega
	\quad\text{for every }n
	\qquad\text{and}\qquad
	T_nw_n\to x\in\partial\mathcal C_\Omega\setminus\{0\}.
	\]

	Then \((T_n)\) has a subsequence \((T_{n_k})\) such that
	\[
	T_{n_k}\to T\in\operatorname{End}(V)\setminus\{0\}.
	\]
	Moreover, \(\ker T\cap\Sigma\ne\varnothing\) and \([T]\) is defined on \(\Omega\).
\end{lemma}

\begin{proof}
	Fix a Euclidean norm \(\|\cdot\|\) on \(V\) and use the same notation for the induced operator norm on \(\operatorname{End}(V)\).
	Set \(A_n=T_n/\|T_n\|\).
	Both \(W\) and the unit sphere in \(\operatorname{End}(V)\) are compact.
	We may therefore pass to a subsequence such that
	\[
	w_n\to w\in W,\qquad A_n\to A,\qquad \|A\|=1.
	\]
	We retain the index \(n\) for this subsequence and all further subsequences.
	Since \(A_n(\mathcal C_\Omega)=\mathcal C_\Omega\) for every \(n\) and \(A_n\to A\), we have \(A(\mathcal C_\Omega)\subset\overline{\mathcal C_\Omega}\).

	We claim that \(\ker A\cap\mathcal C_\Omega=\varnothing\).
	Suppose for a contradiction that \(Az=0\) for some \(z\in\mathcal C_\Omega\).
	Let \(u\in V\).
	Since \(\mathcal C_\Omega\) is open, there exists \(\varepsilon>0\) such that \(z\pm\varepsilon u\in\mathcal C_\Omega\).
	It follows that
	\[
	A(z\pm\varepsilon u)=\pm\varepsilon Au
	\in\overline{\mathcal C_\Omega}.
	\]
	Thus \(Au=0\) by sharpness.
	As \(u\) was arbitrary, this contradicts \(\|A\|=1\).
	In particular, \(Aw\ne0\).

	Since \(A_nw_n\to Aw\ne0\) and \(T_nw_n\to x\ne0\), we have
	\[
	\|T_n\|
	=\frac{\|T_nw_n\|}{\|A_nw_n\|}
	\longrightarrow
	\frac{\|x\|}{\|Aw\|}=:c>0.
	\]
	Therefore \(T_n=\|T_n\|A_n\to T:=cA\).
	Since \(w_n\to w\), we have \(Tw=\lim_{n\to\infty}T_nw_n=x\).
	Since \(\ker T=\ker A\), the map \([T]\) is defined on \(\Omega\).

	Let \(g_n:=\lvert\det T_n\rvert^{-1/(d+1)}T_n\in\Aut(\Omega)\) and \(p=[w]\in\Omega\).
	Then
	\[
	g_np=[T_nw]\longrightarrow[Tw]=[x]\in\partial\Omega.
	\]
	By invariance and properness of \(d_\Omega\),
	\[
	d_\Omega(p,g_n^{-1}p)
	=d_\Omega(g_np,p)\longrightarrow\infty.
	\]
	By compactness of \(K\), we may pass to a further subsequence such that \(g_n^{-1}p\to y\in K\).
	The preceding divergence implies that \(y\in\partial\Omega\).

	Since \(T_n\to T\ne0\) and \([g_n]=[T_n]\), we have \([g_n]\to[T]\) in \(\PP(\operatorname{End}(V))\).
	By Islam and Zimmer~\cite[Proposition~5.6]{IZ21}, we have \(y\in\PP(\ker T)\).
	Hence the normalized lift of \(y\) belongs to \(\ker T\cap\Sigma\).
\end{proof}

\subsection{Proximal limit sets}\label{subsec:limit-set-preliminaries}

An element \(g\in\SLpm(V)\) is \emph{proximal} if it has a real eigenvalue of algebraic multiplicity one whose modulus exceeds that of every other eigenvalue.
For such an element \(g\), the corresponding eigenline represents the unique attracting fixed point of \(g\) in \(\PP(V)\).
Following Benoist~\cite[Section~2.4]{Ben00}, we denote this point by \(x_g^+\).
A subgroup of \(\SLpm(V)\) is \emph{proximal} if it contains a proximal element.

Let \(\Gamma\) be a subgroup of \(\Aut(\Omega)\).
We define the \emph{proximal limit set} of \(\Gamma\) by
\[
\Lambda_\Gamma:=\overline{\{x_g^+:g\in\Gamma\text{ is proximal}\}},
\]
where the closure is taken in \(\PP(V)\).

\begin{lemma}[{Zimmer~\cite[Observation~2.18, first assertion]{Zim23}}]\label{lem:extremefacts}
	Let \(\Omega\subset\PP(V)\) be a properly convex domain and put \(K=\overline\Omega\).
	If \(g\in\Aut(\Omega)\) is proximal, then its attracting fixed point is an extremal point of \(K\).
\end{lemma}

A subgroup of \(\SLpm(V)\) is \emph{irreducible} if it preserves no nonzero proper linear subspace of \(V\).
It is \emph{strongly irreducible} if each of its finite-index subgroups is irreducible.

\begin{lemma}[{Benoist~\cite[Proposition~3.1(1) and Lemma~2.5(2b)]{Ben00}}]\label{lem:limit-set-minimality}
	Let \(\Omega\subset\PP(V)\) be a properly convex domain.
	Let \(\Gamma<\Aut(\Omega)\) be an irreducible subgroup.
	Then \(\Lambda_\Gamma\) is nonempty and is contained in the closure of every \(\Gamma\)-orbit in \(\PP(V)\).
	In particular, \(\Lambda_\Gamma\) is the unique minimal nonempty closed \(\Gamma\)-invariant subset of \(\PP(V)\).
\end{lemma}

\begin{lemma}\label{prop:abstract-extreme-points}
	Let \(\Omega\subset\PP(V)\) be a properly convex domain and put \(K=\overline\Omega\).
	Let \(\Gamma\) be a subgroup of \(\Aut(\Omega)\).
	If \(\Omega=\Int\Conv(\Lambda_\Gamma)\), then \(\Lambda_\Gamma=\overline{\Ext(K)}\).
\end{lemma}

\begin{proof}
	By Lemma~\ref{lem:extremefacts} and the definition of \(\Lambda_\Gamma\), we have \(\Lambda_\Gamma\subset\overline{\Ext(K)}\subset K\).
	As a closed subset of \(K\), \(\Lambda_\Gamma\) is compact.
	Its convex hull is also compact since the affine chart is finite-dimensional.
	By assumption and the convexity of \(K\), we have
	\[
	\Omega\subset\Conv(\Lambda_\Gamma)\subset K.
	\]
	Taking closures, we obtain \(K=\Conv(\Lambda_\Gamma)\).

	Let \(e\in\Ext(K)\).
	We can write
	\[
	e=\sum_{i=1}^m t_i\xi_i,
	\qquad
	\xi_i\in\Lambda_\Gamma,\quad t_i>0,\quad
	\sum_{i=1}^m t_i=1.
	\]
	Since \(e\) is extremal and all \(t_i\) are positive, we have \(\xi_i=e\) for every \(i\).
	Hence \(\Ext(K)\subset\Lambda_\Gamma\).
	Since \(\Lambda_\Gamma\) is closed, we conclude that \(\Lambda_\Gamma=\overline{\Ext(K)}\).
\end{proof}

\subsection{Coxeter polytopes and Vinberg domains}
\label{subsec:coxeter-preliminaries}

Let \(P\subset\PP(V)\) be a compact convex set with nonempty interior.
We call \(P\) a \emph{projective polytope} if it is the intersection of finitely many closed half-spaces in some affine chart.
By a \emph{face} of \(P\), we mean an open face of \(P\) as defined in Section~\ref{subsec:convex-preliminaries}.
A face of \(P\) is \emph{proper} if it is contained in \(\partial P\).
A \emph{facet} is a face of codimension one, and a \emph{vertex} is a face of dimension zero.

A \emph{projective reflection} of \(\PP(V)\) is an element of order two in \(\SLpm(V)\) that fixes a hyperplane of \(V\) pointwise.
Every projective reflection \(\sigma\) has the form
\[
\sigma=\operatorname{Id}-\alpha\otimes v,
\qquad
\alpha\in V^*,\quad v\in V,\quad\alpha(v)=2.
\]
Here \((\alpha\otimes v)(x)=\alpha(x)v\) for \(x\in V\).

A \emph{Cartan matrix} on a finite set \(S\) is a real matrix \(C=(c_{st})_{s,t\in S}\) satisfying the following conditions:
\begin{enumerate}[label=\textup{(\arabic*)},leftmargin=*,itemsep=0.2ex]
	\item \(c_{ss}=2\) for every \(s\in S\).
	\item \(c_{st}\leq0\) for all distinct \(s,t\in S\).
	\item For all distinct \(s,t\in S\), we have \(c_{st}=0\) if and only if \(c_{ts}=0\).
	\item For all distinct \(s,t\in S\), either \(c_{st}c_{ts}\geq4\) or \(c_{st}c_{ts}=4\cos^2(\pi/m)\) for some integer \(m\geq2\).
\end{enumerate}

Given a Cartan matrix \(C=(c_{st})_{s,t\in S}\), set \(m_{ss}=1\) for \(s\in S\).
For distinct \(s,t\in S\), define
\[
m_{st}:=
\begin{cases}
	m & \text{if }c_{st}c_{ts}=4\cos^2(\pi/m)
	\text{ for an integer }m\geq2,\\
	\infty & \text{if }c_{st}c_{ts}\geq4.
\end{cases}
\]
We call \(M=(m_{st})_{s,t\in S}\) the \emph{Coxeter matrix} of \(C\).
The associated \emph{Coxeter group} is
\[
W_C:=\left\langle S\ \middle|\
s^2=1\text{ for }s\in S,
\quad
(st)^{m_{st}}=1
\text{ for distinct }s,t\in S\text{ with }m_{st}<\infty
\right\rangle.
\]

For \(I\subset S\), let \(W_I\) be the \emph{standard subgroup} of \(W_C\) generated by \(I\).
For nonempty \(I\), let \(C_I\) be the principal submatrix of \(C\) indexed by \(I\).
The Coxeter matrix of \(W_I\) with respect to \(I\) is \((m_{st})_{s,t\in I}\).
The \emph{Coxeter diagram} of \(W_C\) has vertex set \(S\), with an edge joining distinct \(s,t\in S\) if and only if \(m_{st}\geq3\).
An edge joining \(s\) and \(t\) has label \(m_{st}\), with the label \(3\) omitted.

We call \(C\) and \(W_C\) \emph{irreducible} if this diagram is connected.
For each connected component with vertex set \(I\), we call \(W_I\) an \emph{irreducible factor} of \(W_C\).
If \(s\) and \(t\) belong to different connected components, then \(m_{st}=2\) and \(c_{st}=c_{ts}=0\).
It follows from the presentation that \(W_C\) is the direct product of its irreducible factors.
If we order \(S\) by connected component, then \(C\) is block diagonal.
We call its diagonal blocks the \emph{irreducible blocks} of \(C\).

Let \(P\subset\PP(V)\) be a projective polytope with facet set \(S\).
A \emph{Coxeter polytope structure} on \(P\) consists of pairs \((\alpha_s,v_s)\in V^*\times V\), indexed by \(s\in S\), satisfying the following two conditions:
\begin{enumerate}[label=\textup{(\arabic*)},leftmargin=*,itemsep=0.2ex]
	\item The matrix \(C_P:=(\alpha_s(v_t))_{s,t\in S}\) is a Cartan matrix on \(S\).
	\item The convex cone
	\[
	\Delta_P:=\bigcap_{s\in S}\{x\in V:\alpha_s(x)\leq0\}
	\]
	is a lift of \(P\) in \(V\).
\end{enumerate}
A \emph{Coxeter polytope} is a projective polytope equipped with a Coxeter polytope structure.

None of the inequalities defining \(\Delta_P\) is redundant, since each \(v_s\) violates precisely the inequality indexed by \(s\).
We may therefore relabel the pairs so that \(\overline{s}=P\cap\PP(\ker\alpha_s)\) for every \(s\in S\).
We write \(W_P:=W_{C_P}\) and use the same symbol for a facet and its corresponding generator.
We call \(P\) \emph{irreducible} if \(C_P\) is irreducible.

For \(s\in S\), put \(\sigma_s:=\operatorname{Id}-\alpha_s\otimes v_s\).
By Vinberg~\cite[Theorems~1--2]{Vin71}, the assignment \(s\mapsto\sigma_s\) extends to a discrete and faithful representation
\[
\rho_P:W_P\longrightarrow\SLpm(V).
\]
We call \(\rho_P\) the \emph{Vinberg representation} of \(P\).
Its image \(\Gamma:=\rho_P(W_P)\) is the \emph{reflection group} of \(P\).

The \emph{Vinberg domain} of \(P\) is
\[
\Omega:=\Int\left(\bigcup_{\gamma\in\Gamma}\gamma P\right).
\]

Let \(C\) be an irreducible Cartan matrix.
The matrix \(2I-C\) is nonnegative and irreducible.
Let \(r\) denote the spectral radius of \(2I-C\).
We define the \emph{Perron-Frobenius eigenvalue} of \(C\) by \(\lambda_C:=2-r\).
We say that \(C\) has \emph{positive}, \emph{zero}, or \emph{negative type} according as \(\lambda_C\) is positive, zero, or negative.
For a reducible Cartan matrix, we define each type by requiring all its irreducible blocks to have that type.

We assign the same type to a Coxeter polytope as to its Cartan matrix.
A Coxeter \(d\)-polytope \(P\) is \emph{elliptic} if \(C_P\) has positive type.
We call \(P\) \emph{parabolic} if \(C_P\) has zero type and rank \(d\).
We call \(P\) \emph{loxodromic} if \(C_P\) has negative type and rank \(d+1\).

By Vinberg~\cite[Proposition~25]{Vin71}, the domain \(\Omega\) is properly convex if and only if \(P\) has negative type.
In this case, \(\Gamma\) preserves a sharp open convex cone lifting \(\Omega\).
Thus \(\Gamma<\Aut(\Omega)\) and the action of \(\Gamma\) on \(\Omega\) is faithful.
This action is properly discontinuous by Marquis~\cite[Theorem~2.2(3)]{Mar17}.

An irreducible Coxeter group is \emph{large} if it has a finite-index subgroup admitting a surjection onto a nonabelian free group.
Following Fl\'echelles and Hwang~\cite[Section~3.1]{FH26}, we call a reducible Coxeter group large if every irreducible factor is large.
A Coxeter polytope \(P\) is \emph{large} if \(W_P\) is large.

For each nonempty proper face \(F\) of \(P\), let \(S_F\) be the set of facets whose closures contain \(F\).
For every \(x\in\Delta_P\setminus\{0\}\) with \([x]\in F\), we have
\[
S_F=\{s\in S:\alpha_s(x)=0\}.
\]

For \(p\in\PP(V)\), let \(\widehat p\subset V\) be the one-dimensional subspace representing \(p\).
We write
\[
\pi_p:\PP(V)\setminus\{p\}\longrightarrow\PP(V/\widehat p)
\]
for the map induced by the quotient \(V\to V/\widehat p\).

For a vertex \(p\) of \(P\), we define its \emph{link} by
\[
P_p:=\pi_p(P\setminus\{p\}).
\]
We write \(S_p\) for \(S_{\{p\}}\) and put \(\Gamma_p:=\rho_P(W_{S_p})\).
Each reflection \(\sigma_s\) with \(s\in S_p\) fixes \(\widehat p\) pointwise and induces a reflection on \(V/\widehat p\).
For \(d\geq2\), we equip \(P_p\) with the Coxeter polytope structure induced by the pairs \((\alpha_s,v_s)_{s\in S_p}\)~\cite[Section~3.1]{Mar17}.
The Cartan matrix of \(P_p\) is \(C_{S_p}\).

We call \(p\) \emph{elliptic} or \emph{parabolic} if \(P_p\) is elliptic or parabolic, respectively.
Since the link \(P_p\) has dimension \(d-1\), \(p\) is parabolic if and only if \(C_{S_p}\) has zero type and rank \(d-1\).
If \(P\) is a segment, then \(P_p\) is a point.
By convention, this link is elliptic and has Cartan matrix \(C_{S_p}=(2)\).

\begin{definition}\label{def:perfectness}
	Let \(P\) be a Coxeter polytope.
	\begin{enumerate}[label=\textup{(\arabic*)},leftmargin=*,itemsep=0.2ex]
		\item \(P\) is \emph{perfect} if every vertex of \(P\) is elliptic.
		\item \(P\) is \emph{\(2\)-perfect} if every vertex link of \(P\) is perfect.
		\item \(P\) is \emph{quasiperfect} if every vertex of \(P\) is either elliptic or parabolic.
	\end{enumerate}
\end{definition}

By Vinberg~\cite[Lemma~16 and Proposition~26]{Vin71}, every quasiperfect Coxeter polytope of negative type is irreducible and loxodromic.
For every such polytope \(P\), the representation \(\rho_P\) is irreducible by Marquis~\cite[Theorem~2.16]{Mar17}.
If, in addition, \(W_P\) is large, then \(\rho_P\) is strongly irreducible~\cite[Theorem~2.18]{Mar17}.

\begin{lemma}\label{lem:extreme-points}
	Let \(P\subset\PP(V)\) be a quasiperfect Coxeter \(d\)-polytope of negative type, where \(d\geq2\).
	Let \(\Gamma\) and \(\Omega\) be its reflection group and Vinberg domain, respectively.
	Let \(\Lambda_\Gamma\) be the proximal limit set of \(\Gamma\) and put \(K=\overline\Omega\).
	Then
	\begin{equation}\label{eq:convex-hull}
		\Omega=\Int\Conv(\Lambda_\Gamma).
	\end{equation}
	In particular, \(\Lambda_\Gamma=\overline{\Ext(K)}\).
\end{lemma}

\begin{proof}
	Since \(P\) is quasiperfect, each vertex link is elliptic or parabolic and hence perfect by Vinberg~\cite[p.~1114]{Vin71}.
	Thus \(P\) is \(2\)-perfect.
	Let \(\Lambda_P\) denote the limit set of \(\Gamma\) as described by Marquis~\cite[Lemma~1.12 and Remark~2.17]{Mar17}.
	Since \(P\) is also loxodromic, we have \(\Omega=\Int\Conv(\Lambda_P)\) by Marquis~\cite[proof of Theorem~8.2, p.~865]{Mar17}.

	Since \(\Gamma\) is irreducible, \(\Lambda_\Gamma\) is nonempty by Lemma~\ref{lem:limit-set-minimality}.
	Hence \(\Gamma\) is proximal.
	By Benoist~\cite[Lemma~2.9]{Ben00}, \(\Lambda_\Gamma=\Lambda_P\).
	This proves~\eqref{eq:convex-hull}.
	The second assertion follows from Lemma~\ref{prop:abstract-extreme-points}.
\end{proof}

\subsection{Parabolic vertices}\label{subsec:cusp-inputs}

Let \(P\subset\PP(V)\) be a quasiperfect Coxeter \(d\)-polytope of negative type, where \(d\geq2\).
Let \(\Gamma\) and \(\Omega\) be its reflection group and Vinberg domain, respectively.
Set \(K=\overline\Omega\) and put
\[
\mathcal V_\infty:=\{p\in\partial\Omega:p\text{ is a vertex of }P\},
\qquad
\mathcal Q:=\Gamma\cdot\mathcal V_\infty.
\]

By Section~\ref{subsec:coxeter-preliminaries}, \(P\) is irreducible and loxodromic.
As shown in the proof of Lemma~\ref{lem:extreme-points}, \(P\) is \(2\)-perfect.
By Marquis~\cite[Propositions~3.1 and~4.4]{Mar17}, we have
\begin{equation}\label{eq:boundary-vertices}
	P\cap\partial\Omega
	=\mathcal V_\infty
	=\{p\in P:p\text{ is a parabolic vertex of }P\}.
\end{equation}
The set \(\mathcal V_\infty\) is finite.
It is nonempty if and only if \(P\) is nonperfect.

Let \(p\in\mathcal V_\infty\) and write \(p=[v]\) with \(v\in\Delta_P\setminus\{0\}\).
Let \(\gamma\in\Stab_\Gamma(p)\).
Since \(\gamma\) preserves \(\overline{\mathcal C_\Omega}\), it preserves the unique positive ray in this cone projecting to \(p\).
Thus \(\gamma v\) is a positive multiple of \(v\) and belongs to \(\Delta_P\).
By Vinberg~\cite[Propositions~2 and~8]{Vin71}, we have \(\Gamma v\cap\Delta_P=\{v\}\).
Hence \(\gamma v=v\) and \(\Stab_\Gamma(p)=\Stab_\Gamma(v)\).
By Vinberg~\cite[Theorem~2(5)]{Vin71}, we have
\begin{equation}\label{eq:full-stabilizer}
	\Stab_\Gamma(p)=\Gamma_p
	\qquad(p\in\mathcal V_\infty).
\end{equation}

For \(p\in\partial\Omega\), put \(D_p\Omega:=\pi_p(\Omega)\).
If \(p\in\mathcal V_\infty\), then \(D_p\Omega\) is the Vinberg domain of \(P_p\) by Marquis~\cite[Remark~4.1]{Mar17}.
Since \(P_p\) is parabolic, \(D_p\Omega\) is an affine chart by Vinberg~\cite[Proposition~23]{Vin71}.
The group \(\Gamma_p\) acts properly discontinuously and cocompactly on \(D_p\Omega\), with \(P_p\) as a compact fundamental chamber~\cite[Theorem~2.2 and Corollary~2.3]{Mar17}.

By Marquis~\cite[Proposition~4.7]{Mar17}, every \(p\in\mathcal V_\infty\) is round and belongs to \(\Lambda_\Gamma\).
Moreover, for each \(p\in\mathcal V_\infty\), there exists a \(\Gamma_p\)-invariant open ellipsoid \(E_p\subset\Omega\) such that
\[
\overline{E_p}\cap\partial\Omega=\{p\}.
\]
Since both \(\Lambda_\Gamma\) and \(\Round(K)\) are \(\Gamma\)-invariant, we have \(\mathcal Q=\Gamma\cdot\mathcal V_\infty\subset\Lambda_\Gamma\cap\Round(K)\).

\section{Full proximal limit sets}\label{sec:full-limit-set}

We prove the forward implication of Theorem~\ref{thm:main} in Section~\ref{subsec:necessity}.
We then turn to the converse.
In Section~\ref{subsec:perfect-case}, we treat the perfect case using known results on divisible domains.
In Section~\ref{subsec:local-cusp-geometry}, we define cocompact truncations and construct nested families of ellipsoids invariant under parabolic vertex stabilizers.
We use these ellipsoids in Section~\ref{subsec:cusp-truncation} to obtain a cocompact truncation in the nonperfect case.
In Section~\ref{subsec:completion-main}, we prove an orbit closure criterion and apply it to complete the proof of Theorem~\ref{thm:main}.
In Section~\ref{subsec:boundary-dynamics}, we characterize largeness for quasiperfect \(P\) in terms of the boundary action of \(\Gamma\).

\subsection{Necessity of largeness and quasiperfectness}\label{subsec:necessity}

Throughout this subsection, let \(P\), \(\Gamma\), and \(\Omega\) be as in Theorem~\ref{thm:main}.
We do not assume that \(P\) is quasiperfect or irreducible.

A nonempty proper face \(F\) of \(P\) is \emph{of negative type} if \(C_{S_F}\) has negative type.

\begin{lemma}\label{lem:negative-face-orbits}
	Let \(F\) be a nonempty proper face of \(P\) and suppose that \(F\) has negative type.
	Then \(F\subset\partial\Omega\).
	For every \(y\in\Omega\), the closure of \(\Gamma y\) in \(\PP(V)\) is disjoint from \(F\).
	In particular, \(F\subset\partial\Omega\setminus\Lambda_\Gamma\).
\end{lemma}

\begin{proof}
	We identify \(W_P\) with \(\Gamma\) via \(\rho_P\).
	Each irreducible block of \(C_{S_F}\) has negative type.
	By Danciger et al.~\cite[Fact~3.17(1)]{DGKLM25}, every irreducible factor of \(W_{S_F}\) is infinite.
	The group \(W_{S_F}\) fixes \(F\) pointwise.
	Since \(\Gamma\) acts properly discontinuously on \(\Omega\), every point of \(\Omega\) has finite stabilizer.
	It follows that \(F\subset P\setminus\Omega\subset\partial\Omega\).

	Fix \(y\in\Omega\).
	By Vinberg~\cite[Theorem~2(3)--(4)]{Vin71}, the orbit \(\Gamma y\) meets \(P\) in a unique point \([o]\).
	Suppose for a contradiction that \(\overline{\Gamma y}\cap F\) contains a point \([x]\).
	Choose the sign of \(\mathcal C_\Omega\) so that \(\Int\Delta_P\subset\mathcal C_\Omega\).
	Then \(\Delta_P\subset\overline{\mathcal C_\Omega}\).
	Let \(o\) and \(x\) be the normalized lifts of \([o]\) and \([x]\), respectively, as in Section~\ref{subsec:linear-lifts}.
	By our choice of sign, both lie in \(\Delta_P\).
	Since \(\Gamma[o]=\Gamma y\), we can choose \(w_n\in W_P\) such that \([w_no]\to[x]\).
	The normalized lifts \(x_n\) of \([w_no]\) converge to \(x\) by continuity.
	Since \(\Gamma\) preserves \(\mathcal C_\Omega\), we have \(x_n=c_nw_no\) for some \(c_n>0\).

	Let \(\ell\) denote the word length in \(W_P\) with respect to \(S\).
	Suppose that \(w\in W_P\) and \(t\in S_F\) satisfy \(\ell(tw)>\ell(w)\).
	Then \(\ell(w^{-1}t)=\ell(tw)>\ell(w)=\ell(w^{-1})\).
	Under the dual action of \(W_P\) on \(V^*\), the element \(w^{-1}\) sends \(\alpha_t\) to \(\alpha_t\circ w\).
	By Danciger et al.~\cite[Lemma~5.5]{DGKLM25} applied to \(w^{-1}\), we have
	\[
	\alpha_t\circ w\in\sum_{s\in S}\mathbb R_{\geq0}\alpha_s.
	\]
	Since \(o\in\Delta_P\), we obtain \(\alpha_t(wo)\leq0\).
	As \(\ell(tw)=\ell(w)\pm1\), it follows that
	\[
	\alpha_t(wo)>0\quad\Longrightarrow\quad\ell(tw)<\ell(w).
	\]

	For each \(n\), start with \(w=w_n\) and \(z=x_n\).
	Whenever \(\alpha_t(z)>0\) for some \(t\in S_F\), replace \((w,z)\) by \((tw,\sigma_t z)\).
	Since \(\sigma_t(c_nwo)=c_n(tw)o\), the identity \(z=c_nwo\) holds throughout the process.
	At each step, we have \(\alpha_t(wo)=c_n^{-1}\alpha_t(z)>0\) and hence \(\ell(tw)<\ell(w)\).
	Thus the process terminates after at most \(\ell(w_n)\) steps.
	Let \(z_n\) denote the final value of \(z\).
	By construction,
	\[
	\alpha_t(z_n)\leq0\qquad(t\in S_F).
	\]

	We claim that \(z_n\to x\).
	Fix a Euclidean norm \(\|\cdot\|\) on \(V\).
	We apply Theorem~3 of Vinberg~\cite{Vin71} to the transpose of each irreducible block of \(C_{S_F}\).
	Since each block has negative type, we obtain a vector \(b\in\mathbb R^{S_F}\) such that
	\[
	b>0,\qquad b^{\mathsf T}C_{S_F}<0
	\]
	coordinatewise.
	Define \(\varphi\in V^*\) by
	\[
	\varphi=-\sum_{s\in S_F}b_s\alpha_s.
	\]
	For every \(t\in S_F\), we have
	\[
	\varphi(v_t)
	=-\sum_{s\in S_F}b_s\alpha_s(v_t)
	=-(b^{\mathsf T}C_{S_F})_t>0.
	\]
	Since \(S_F\) is finite, we may rescale \(b\) and \(\varphi\) by a common positive factor so that
	\[
	\varphi(v_t)\geq\|v_t\|\qquad(t\in S_F).
	\]

	Whenever we replace \(z\) by \(\sigma_t z\), we have \(\alpha_t(z)>0\) and hence
	\begin{equation}\label{eq:reflection-step}
		\|z-\sigma_t z\|
		=\alpha_t(z)\|v_t\|
		\leq\alpha_t(z)\varphi(v_t)
		=\varphi(z)-\varphi(\sigma_t z).
	\end{equation}
	Since \(b>0\) and \(\alpha_s(z_n)\leq0\) for every \(s\in S_F\), we have \(\varphi(z_n)\geq0\).
	Summing~\eqref{eq:reflection-step} over all steps and applying the triangle inequality, we obtain
	\[
	\|x_n-z_n\|
	\leq\varphi(x_n)-\varphi(z_n)
	\leq\varphi(x_n).
	\]
	Since \([x]\in F\), we have \(\alpha_s(x)=0\) for every \(s\in S_F\).
	Thus \(\varphi(x_n)\to\varphi(x)=0\) as \(x_n\to x\).
	Hence \(\|x_n-z_n\|\to0\) and \(z_n\to x\).

	For every \(s\in S\setminus S_F\), we have \(\alpha_s(x)<0\).
	Since \(z_n\to x\) and \(S\) is finite, we have \(\alpha_s(z_n)<0\) for all \(s\in S\setminus S_F\) and all sufficiently large \(n\).
	By construction, \(\alpha_t(z_n)\leq0\) for every \(t\in S_F\).
	Hence \(z_n\in\Delta_P\) for all sufficiently large \(n\).
	For all such \(n\), we have \([z_n]\in P\cap\Gamma y=\{[o]\}\).
	Passing to the limit, we obtain \([x]=[o]\in\Omega\), contrary to \([x]\in F\subset\partial\Omega\).
	Thus \(\overline{\Gamma y}\cap F=\varnothing\).

	Since \(P\) has negative type, \(\Gamma\) is proximal by Danciger et al.~\cite[Corollary~3.25(1)]{DGKLM25}.
	It follows from \cite[Proposition~2.5(1)]{DGKLM25} that \(\Lambda_\Gamma\subset\overline{\Gamma y}\).
	Hence \(F\subset\partial\Omega\setminus\Lambda_\Gamma\).
\end{proof}

The following criterion is due to Fl\'echelles and Hwang~\cite[Proposition~6.4]{FH26}.\footnote{%
	Seunghoon Hwang shared a corrected version of Proposition~6.3 from his doctoral thesis.
	Proposition~6.4 requires only the case where \(f\) is parabolic and \(S_g\cap S_f^\perp=\varnothing\).
	In this case, \(S_g\setminus S_f\) is nonempty and not orthogonal to \(S_f\).
	This yields the strict inclusion \(S_1\subsetneq S_f\) needed in part~(ii) of the proof of Proposition~6.3.
	In the proof of Proposition~6.4, read \(\operatorname{Span}\{v_s:s\in S_f\}\) for \(V_v\).}

\begin{lemma}\label{lem:no-negative-face}
	Suppose that \(P\) has no nonempty proper face of negative type.
	Then \(P\) is quasiperfect.
\end{lemma}

\begin{proof}[Proof of the forward implication in Theorem~\ref{thm:main}]
	Assume that \(\Lambda_\Gamma=\partial\Omega\).
	By Lemma~\ref{lem:negative-face-orbits}, \(P\) has no nonempty proper face of negative type.
	Hence \(P\) is quasiperfect by Lemma~\ref{lem:no-negative-face}.

	By Section~\ref{subsec:coxeter-preliminaries}, the Coxeter group \(W_P\) and the representation \(\rho_P\) are irreducible.
	The group \(\Gamma\) is generated by finitely many reflections and preserves the sharp open convex cone \(\mathcal C_\Omega\) lifting \(\Omega\).
	It acts properly discontinuously on \(\Omega\) and hence on \(\mathcal C_\Omega\), since the projection \(\mathcal C_\Omega\to\Omega\) is \(\Gamma\)-equivariant.
	Suppose that \(W_P\) is not large.
	Since \(\Gamma\cong W_P\) and \(\mathcal C_\Omega\ne V\), the cone \(\mathcal C_\Omega\) is simplicial by Margulis and Vinberg~\cite[Theorem~1]{MV00}.
	Hence \(\overline\Omega\) is a \(d\)-simplex.
	By Lemma~\ref{lem:extreme-points}, \(\Lambda_\Gamma\) consists of the \(d+1\) vertices of this simplex.
	This contradicts \(\Lambda_\Gamma=\partial\Omega\), since \(\partial\Omega\) is infinite for \(d\geq2\).
	Therefore \(P\) is large.
\end{proof}

\subsection{The perfect case}\label{subsec:perfect-case}

\begin{corollary}\label{prop:perfect-case}
	Let \(P\subset\PP(V)\) be a large perfect Coxeter \(d\)-polytope of negative type, where \(d\geq2\).
	Let \(\Gamma\) and \(\Omega\) be its reflection group and Vinberg domain, respectively.
	Let \(\Lambda_\Gamma\) be the proximal limit set of \(\Gamma\).
	Then \(\Lambda_\Gamma=\partial\Omega\).
	Moreover, \(\partial\Omega\) contains a strongly extremal point.
\end{corollary}

\begin{proof}
	Since \(P\) is perfect, it is quasiperfect.
	By Section~\ref{subsec:coxeter-preliminaries}, \(\Omega\) is properly convex, and \(\Gamma\) is strongly irreducible.
	The group \(\Gamma\) is discrete and acts properly discontinuously on \(\Omega\).
	This action is cocompact by Marquis~\cite[Theorem~6.1]{Mar17}.
	Thus \(\Gamma\) divides \(\Omega\).

	Let \(\Gamma^+=\Gamma\cap\mathrm{SL}(V)\).
	Since \(\Gamma^+\) has index two in \(\Gamma\), it is strongly irreducible and divides \(\Omega\).
	By Marquis~\cite[Corollary~3.13]{Mar14}, \(\Omega\) is irreducible.

	Set \(K=\overline\Omega\).
	Suppose first that \(\Omega\) is nonsymmetric.
	By Zimmer's higher-rank rigidity theorem, in the form recalled by Blayac~\cite[Section~1.1]{Bla24}, \(\partial\Omega\) contains a strongly extremal point.
	By Blayac~\cite[Section~1.2 and Corollary~1.4]{Bla24}, \(\overline{\Ext(K)}=\partial\Omega\).

	Suppose now that \(\Omega\) is symmetric.
	By Section~\ref{subsec:coxeter-preliminaries}, \(P\) is irreducible and loxodromic.
	By Marquis~\cite[proof of Theorem~7.4]{Mar17}, \(\Omega\) is an ellipsoid.
	Every point of \(\partial\Omega\) is strongly extremal.
	In particular, \(\Ext(K)=\partial\Omega\).

	In either case, it follows from Lemma~\ref{lem:extreme-points} that
	\[
	\Lambda_\Gamma=\overline{\Ext(K)}=\partial\Omega. \qedhere
	\]
\end{proof}

\subsection{Cocompact truncations and invariant ellipsoids}\label{subsec:local-cusp-geometry}

\begin{definition}\label{def:compact-cusp-truncation}
	Let \(\Omega\subset\PP(V)\) be a properly convex domain.
	Let \(\Gamma<\Aut(\Omega)\) be a discrete subgroup.
	A \emph{cocompact truncation} of \(\Omega\) consists of a possibly empty \(\Gamma\)-invariant set \(\mathcal Q\subset\Lambda_\Gamma\) and a family \((H_q)_{q\in\mathcal Q}\) of open convex subsets of \(\Omega\) with the following properties:
	\begin{enumerate}[label=\textup{(\arabic*)}]
		\item \(H_{\gamma q}=\gamma H_q\) for all \(q\in\mathcal Q\) and \(\gamma\in\Gamma\).
		\item The sets \(H_q\) are pairwise disjoint.
		\item \(\overline{H_q}\cap\partial\Omega=\{q\}\) for every \(q\in\mathcal Q\).
		\item The set
		\[
		X:=\Omega\setminus\bigcup_{q\in\mathcal Q}H_q
		\]
		contains a compact subset \(C_0\) that meets every \(\Gamma\)-orbit in \(X\).
		Equivalently, \(\Gamma\backslash X\) is compact.
	\end{enumerate}
\end{definition}

\begin{figure}[htbp]
	\centering
	\includegraphics[width=0.48\linewidth]{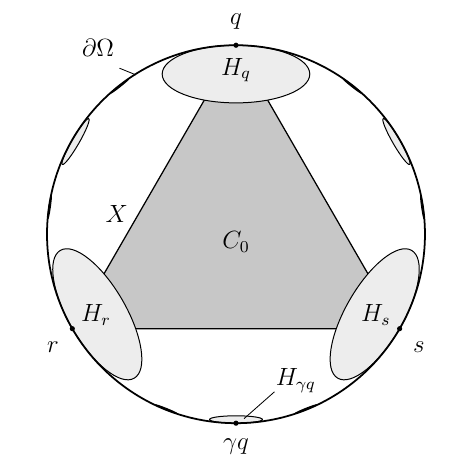}
	\caption{A cocompact truncation of the Klein disk for the ideal triangle \(P\) with vertices \(q,r,s\).
		Here \(\gamma\) is the reflection in the side opposite \(q\).
		Only finitely many horoballs are shown (light gray).
		The compact set \(C_0=P\cap X\) (dark gray) satisfies \(X=\Gamma C_0\).}
	\label{fig:cocompact-truncation}
\end{figure}

Figure~\ref{fig:cocompact-truncation} illustrates condition~\textup{(4)} for the reflection group \(\Gamma\) of an ideal triangle \(P\) in the Klein disk~\(\Omega\).

\begin{lemma}\label{lem:nested-cusp-ellipsoids}
	Let \(P\subset\PP(V)\) be a quasiperfect Coxeter \(d\)-polytope of negative type, where \(d\geq2\).
	Let \(\Omega\) be its Vinberg domain and let \(p\) be a parabolic vertex of \(P\).
	There exists a family \((E_{p,t})_{t\geq0}\) of open ellipsoids with the following properties:
	\begin{enumerate}[label=\textup{(\arabic*)}]
		\item \(\gamma E_{p,t}=E_{p,t}\) for all \(\gamma\in\Gamma_p\) and \(t\geq0\).
		\item If \(t'>t\geq0\), then \(\overline{E_{p,t'}}\setminus\{p\}\subset E_{p,t}\).
		\item For every \(t\geq0\), we have \(E_{p,t}\subset\Omega\) and \(\overline{E_{p,t}}\cap\partial\Omega=\{p\}\).
		\item \(\overline{E_{p,t}}\to\{p\}\) in the Hausdorff topology on compact subsets of \(\PP(V)\) as \(t\to\infty\).
	\end{enumerate}
\end{lemma}

\begin{proof}
	By Section~\ref{subsec:cusp-inputs}, we may choose a \(\Gamma_p\)-invariant open ellipsoid \(E_p\subset\Omega\) such that
	\[
	\overline{E_p}\cap\partial\Omega=\{p\}.
	\]
	Let \(Q\) be a quadratic form of signature \((1,d)\) such that
	\[
	E_p=\PP\bigl(\{x\in V:Q(x)>0\}\bigr).
	\]

	Fix \(\gamma\in\Gamma_p\).
	Since \(\gamma E_p=E_p\), the quadratic forms \(Q\circ\gamma\) and \(Q\) define the same ellipsoid.
	Hence \(Q\circ\gamma=c_\gamma Q\) for some \(c_\gamma>0\).
	Let \(A\) be the symmetric matrix of \(Q\) in a basis of \(V\).
	Taking determinants in \(\gamma^{\mathsf T}A\gamma=c_\gamma A\), we obtain
	\[
	c_\gamma^{d+1}=(\det\gamma)^2=1.
	\]
	Since \(c_\gamma>0\), we have \(c_\gamma=1\).
	Therefore
	\[
	Q(\gamma x)=Q(x)
	\qquad(\gamma\in\Gamma_p,\ x\in V).
	\]

	Let \(e_0\in V\setminus\{0\}\) satisfy \(p=[e_0]\).
	By Section~\ref{subsec:coxeter-preliminaries}, we have \(\gamma e_0=e_0\) for every \(\gamma\in\Gamma_p\).
	Since \(p\in\partial E_p\), we have \(Q(e_0)=0\).
	By Section~\ref{subsec:cusp-inputs}, \(\Omega\) has a unique supporting hyperplane \(\mathcal H_p\) at \(p\).
	Since \(E_p\subset\Omega\) and \(p\in\partial E_p\), the hyperplane \(\mathcal H_p\) also supports \(E_p\).
	Thus \(\mathcal H_p\) is the tangent hyperplane to \(\partial E_p\) at \(p\).

	Since \(Q\) has signature \((1,d)\) and \(Q(e_0)=0\), we can extend \(e_0\) to a basis \((e_0,e_1,\ldots,e_d)\) of \(V\) such~that
	\[
	Q\left(\sum_{i=0}^{d}x_i e_i\right)
	=2x_0x_d-\sum_{i=1}^{d-1}x_i^2
	\qquad(x_0,\ldots,x_d\in\mathbb R).
	\]
	For a nonzero vector \(x=\sum_{i=0}^{d}x_i e_i\), write \([x]=[x_0:x_1:\cdots:x_d]\).
	In particular, \(p=[1:0:\cdots:0]\).
	The linear part of \(Q(e_0+x)\) is \(2x_d\).
	Therefore
	\[
	\mathcal H_p
	=\bigl\{[x_0:x_1:\cdots:x_d]\in\PP(V):x_d=0\bigr\}.
	\]

	We follow the construction in Marquis~\cite[proof of Lemma~4.9]{Mar17}.
	For \(t\geq0\), define
	\[
	Q_t(x):=Q(x)-t x_d^2
	=2x_0x_d-\sum_{i=1}^{d-1}x_i^2-tx_d^2.
	\]
	Set \(E_{p,t}:=\PP\bigl(\{x\in V:Q_t(x)>0\}\bigr)\).
	Let \(T_t:V\to V\) be the invertible linear map defined by \(T_t x=x-\frac{t}{2}x_d e_0\).
	Since \(Q_t=Q\circ T_t\), the form \(Q_t\) has signature \((1,d)\).
	Hence \(E_{p,t}\) is an open ellipsoid.

	To prove item~\textup{(1)}, fix \(\gamma\in\Gamma_p\).
	Since \(\gamma e_0=e_0\) and \(Q\circ\gamma=Q\), we have
	\[
	2(\gamma x)_d
	=Q(e_0+\gamma x)-Q(\gamma x)
	=Q(e_0+x)-Q(x)
	=2x_d
	\qquad(x\in V).
	\]
	Thus \(Q_t\circ\gamma=Q_t\) and hence \(\gamma E_{p,t}=E_{p,t}\) for every \(t\geq0\).

	To prove item~\textup{(2)}, fix \(0\leq t<t'\).
	Let \(x\in V\setminus\{0\}\) satisfy \([x]\in\overline{E_{p,t'}}\setminus\{p\}\).
	Then \(Q_{t'}(x)\geq0\).
	If \(x_d=0\), then
	\[
	0\leq Q_{t'}(x)=-\sum_{i=1}^{d-1}x_i^2.
	\]
	This forces \(x_1=\cdots=x_{d-1}=0\) and hence \([x]=[e_0]=p\), a contradiction.
	Hence \(x_d\ne0\), and
	\[
	Q_t(x)=Q_{t'}(x)+(t'-t)x_d^2>0.
	\]
	Therefore \([x]\in E_{p,t}\).

	To prove item~\textup{(3)}, first note that \(E_{p,0}=E_p\) since \(Q_0=Q\).
	The case \(t=0\) follows from the choice of \(E_p\).
	Now fix \(t>0\).
	Since \(Q_t(e_0)=0\), the point \(p=[e_0]\) lies on \(\partial E_{p,t}\).
	By item~\textup{(2)}, we have
	\[
	\overline{E_{p,t}}\setminus\{p\}
	\subset E_{p,0}\subset\Omega.
	\]
	It follows that \(E_{p,t}\subset\Omega\) and \(\overline{E_{p,t}}\cap\partial\Omega=\{p\}\).

	To prove item~\textup{(4)}, we first show that
	\[
	\bigcap_{t\geq0}\overline{E_{p,t}}=\{p\}.
	\]
	By item~\textup{(3)}, \(p\) belongs to this intersection.
	Suppose that the intersection contains another point \([x]\).
	By item~\textup{(2)}, we have \([x]\in E_{p,0}\subset\Omega\).
	Since \(\mathcal H_p=\{x_d=0\}\) supports \(\Omega\), we have \(x_d\ne0\).
	Thus \(Q_t(x)=Q(x)-t x_d^2\to-\infty\) as \(t\to\infty\).
	This contradicts the fact that \(Q_t(x)\geq0\) for every \(t\geq0\).

	By item~\textup{(2)}, the compact sets \(\overline{E_{p,t}}\) decrease with \(t\).
	By compactness, every open neighborhood of \(p\) contains \(\overline{E_{p,t}}\) for all sufficiently large \(t\).
	Hence \(\overline{E_{p,t}}\to\{p\}\) in the Hausdorff topology as \(t\to\infty\).
\end{proof}

\subsection{Existence of cocompact truncations}\label{subsec:cusp-truncation}

\begin{proposition}\label{prop:cusp-truncation}
	Let \(P\subset\PP(V)\) be a nonperfect quasiperfect Coxeter \(d\)-polytope of negative type, where \(d\geq2\).
	Let \(\Gamma\) and \(\Omega\) be its reflection group and Vinberg domain, respectively.
	Denote by \(\mathcal Q\) the union of the \(\Gamma\)-orbits of the parabolic vertices of \(P\).
	Then the action of \(\Gamma\) on \(\Omega\) admits a cocompact truncation consisting of \(\mathcal Q\) and a family \((H_q)_{q\in\mathcal Q}\) of open ellipsoids.
\end{proposition}

\begin{proof}
	By Section~\ref{subsec:cusp-inputs}, we have \(\mathcal Q=\Gamma\cdot\mathcal V_\infty\subset\Lambda_\Gamma\).
	The proof proceeds in three steps.

\medskip
\noindent\textbf{Step 1. Ellipsoids in vertex stars.}
Fix \(p\in\mathcal V_\infty\) and set
\[
\Star(p):=\left(\bigcup_{\delta\in\Gamma_p}\delta P\right)\cap\Omega.
\]
Let \((E_{p,t})_{t\geq0}\) be the family constructed in the proof of Lemma~\ref{lem:nested-cusp-ellipsoids}.
We claim that \(E_{p,t}\subset\Star(p)\) for all sufficiently large \(t\).
In the coordinates used in that proof, we have
\[
\begin{aligned}
	p&=[1:0:\cdots:0],\\
	\mathcal H_p&=\{x_d=0\},\\
	E_{p,t}
	&=\PP\left(\left\{x\in V:
	2x_0x_d-\sum_{i=1}^{d-1}x_i^2-tx_d^2>0
	\right\}\right)
	\qquad(t\geq0).
\end{aligned}
\]

Replacing the basis vectors \(e_0\) and \(e_d\) by their negatives if necessary, we may assume that \(e_0\in\Delta_P\).
This change preserves the displayed formula for \(E_{p,t}\).
Choose the sign of \(\mathcal C_\Omega\) so that \(\Delta_P\subset\overline{\mathcal C_\Omega}\).
We use the lift of \(E_{p,0}\) given by
\[
\left\{x\in V:x_0>0,\quad
2x_0x_d>\sum_{i=1}^{d-1}x_i^2
\right\}.
\]
This lift has \(e_0\) in its closure and lies in \(\{x_d>0\}\).
Since \(E_{p,0}\subset\Omega\), this connected lift lies in either \(\mathcal C_\Omega\) or \(-\mathcal C_\Omega\).
The latter is impossible since \(e_0\notin-\overline{\mathcal C_\Omega}\) by Section~\ref{subsec:linear-lifts}.
Since \(\mathcal H_p\) supports \(\Omega\), \(x_d\) does not vanish on \(\mathcal C_\Omega\).
By connectedness of \(\mathcal C_\Omega\), we have \(x_d>0\) on \(\mathcal C_\Omega\) and hence \(x_d\geq0\) on \(\Delta_P\).

By Section~\ref{subsec:cusp-inputs}, \(p\) is strongly extremal, and hence \(K\cap\mathcal H_p=\{p\}\).
Thus \(x_d>0\) on \(\Delta_P\setminus\widehat p\).
In the affine chart \(x_d\ne0\) of \(\PP(V)\), we use representatives with \(x_d=1\) and write \(z=x_0\) and \(u=(x_1,\ldots,x_{d-1})\).
We identify the affine chart \(x_d\ne0\) in \(\PP(V/\widehat p)\) with \(\mathbb R^{d-1}\) so that \(\pi_p(z,u)=u\).
Let \(D\subset\mathbb R^{d-1}\) denote the link \(P_p\) in these coordinates.
By Section~\ref{subsec:cusp-inputs}, \(D\) is compact.

Let \(x=z e_0+\sum_{i=1}^{d-1}u_i e_i+e_d\) be the normalized representative of \((z,u)\).
Then \([x]\in P\) if and only if \(\alpha_s(x)\leq0\) for every \(s\in S\).
For \(s\in S_p\), the value of \(\alpha_s(x)\) depends only on \(u\) since \(\alpha_s(e_0)=0\).
For each \(s\in S\setminus S_p\), set \(a_s:=-\alpha_s(e_0)>0\) and define
\[
\beta_s(u):=\alpha_s\left(\sum_{i=1}^{d-1}u_i e_i+e_d\right)
\qquad(u\in\mathbb R^{d-1}).
\]
Then \(\beta_s\) is affine and \(\alpha_s(x)=-a_s z+\beta_s(u)\).

We define \(f:D\to\mathbb R\) by
\[
f(u):=\max_{s\in S\setminus S_p}\frac{\beta_s(u)}{a_s}.
\]
Since \(S\) is finite and each \(\beta_s\) is affine, \(f\) is continuous.
Fix \(u\in D\).
By the definition of \(P_p\), there exists \(z_0\in\mathbb R\) such that \((z_0,u)\in P\).
For each \(s\in S_p\), the inequality \(\alpha_s(x)\leq0\) holds at \(z=z_0\) and hence for every \(z\in\mathbb R\).
By the definition of \(f\), the inequalities \(\alpha_s(x)\leq0\) with \(s\in S\setminus S_p\) hold simultaneously if and only if \(z\geq f(u)\).
Hence
\[
P\setminus\{p\}
=\{(z,u)\in\mathbb R\times D:z\geq f(u)\}.
\]

Setting \(x_d=1\) in the defining inequality for \(E_{p,t}\), we obtain
\[
E_{p,t}
=\left\{(z,u)\in\mathbb R\times\mathbb R^{d-1}:
2z>\sum_{i=1}^{d-1}u_i^2+t\right\}
\qquad(t\geq0).
\]

Since \(D\) is compact and \(f\) is continuous, we can choose \(t\geq0\) such that
\[
t>\max_{u\in D}\left(2f(u)-\sum_{i=1}^{d-1}u_i^2\right).
\]
If \((z,u)\in E_{p,t}\) and \(u\in D\), then
\[
2z>\sum_{i=1}^{d-1}u_i^2+t>2f(u).
\]
Hence \(E_{p,t}\cap\pi_p^{-1}(D)\subset P\).

By Section~\ref{subsec:cusp-inputs}, the \(\Gamma_p\)-translates of \(D\) cover \(D_p\Omega\).
For \(y\in E_{p,t}\), choose \(\delta\in\Gamma_p\) with \(\pi_p(y)\in\delta D\).
By Lemma~\ref{lem:nested-cusp-ellipsoids}(1) and equivariance of \(\pi_p\), we have \(\delta^{-1}y\in E_{p,t}\) and \(\pi_p(\delta^{-1}y)\in D\).
Hence \(\delta^{-1}y\in P\) and \(y\in\delta P\cap\Omega\).
Thus \(E_{p,t}\subset\Star(p)\) for all sufficiently large \(t\).

\medskip
\noindent\textbf{Step 2. Equivariance and disjointness.}
Let \(p_1,\ldots,p_m\in\mathcal V_\infty\) be representatives of the \(\Gamma\)-orbits in \(\mathcal Q\).
Choose pairwise disjoint open neighborhoods \(U_v\subset\PP(V)\) of the vertices \(v\in\mathcal V_\infty\).
For each \(i\) and \(t\geq0\), both \(E_{p_i,t}\) and \(\Star(p_i)\) are \(\Gamma_{p_i}\)-invariant.
For fixed \(t\), the sets \(\gamma E_{p_i,t}\) and \(\gamma\Star(p_i)\) depend only on \(\gamma p_i\) by \eqref{eq:full-stabilizer}.

By Lemma~\ref{lem:nested-cusp-ellipsoids}(4), we have \(\gamma\overline{E_{p_i,t}}\to\{\gamma p_i\}\) as \(t\to\infty\) for each \(i\) and each \(\gamma\in\Gamma\).
By Step~1 and the finiteness of \(\mathcal V_\infty\), we can choose a single \(t\geq0\) such that
\begin{equation}\label{eq:vertex-neighborhoods}
	E_{p_i,t}\subset\Star(p_i)\quad(1\leq i\leq m),
	\qquad
	\gamma\overline{E_{p_i,t}}\subset U_{\gamma p_i}
	\quad(\gamma p_i\in\mathcal V_\infty).
\end{equation}

For each \(q\in\mathcal Q\), write \(q=\gamma p_i\) with \(\gamma\in\Gamma\) and define
\[
H_q:=\gamma E_{p_i,t},\qquad \Star(q):=\gamma\Star(p_i).
\]
The family \((H_q)_{q\in\mathcal Q}\) is \(\Gamma\)-equivariant.
By \eqref{eq:vertex-neighborhoods}, we have \(H_q\subset\Star(q)\).
Every chamber \(\gamma\delta P\) with \(\delta\in\Gamma_{p_i}\) has \(q\) as a vertex.

Suppose that \(H_q\cap H_r\neq\varnothing\) for distinct \(q,r\in\mathcal Q\).
By Vinberg~\cite[Theorems~1--2]{Vin71}, the open chambers \(\gamma(\Int P)\), \(\gamma\in\Gamma\), are pairwise disjoint and have dense union in \(\Omega\).
Since \(H_q\cap H_r\) is open, we can choose \(\eta\in\Gamma\) and \(z\in H_q\cap H_r\cap\eta(\Int P)\).
The chamber \(\eta P\) is the only chamber containing \(z\).
Since \(z\in\Star(q)\cap\Star(r)\), both \(q\) and \(r\) are vertices of \(\eta P\).
By \eqref{eq:boundary-vertices}, \(\eta^{-1}q\) and \(\eta^{-1}r\) are distinct points of \(\mathcal V_\infty\).
By \(\Gamma\)-equivariance of \((H_q)\) and \eqref{eq:vertex-neighborhoods}, we obtain
\[
\eta^{-1}z
\in H_{\eta^{-1}q}\cap H_{\eta^{-1}r}
\subset U_{\eta^{-1}q}\cap U_{\eta^{-1}r}
=\varnothing,
\]
a contradiction.
Hence the sets \(H_q\) are pairwise disjoint.

By Lemma~\ref{lem:nested-cusp-ellipsoids}(3) and the definition of \(H_q\), each \(H_q\) is an open ellipsoid in \(\Omega\) satisfying
\[
\overline{H_q}\cap\partial\Omega=\{q\}.
\]

\medskip
\noindent\textbf{Step 3. Cocompactness.}
Set
\[
X:=\Omega\setminus\bigcup_{q\in\mathcal Q}H_q,
\qquad
C_0:=P\cap X.
\]
The set \(X\) is closed in \(\Omega\) and \(\Gamma\)-invariant.
By the definition of \(\Omega\), each \(x\in X\) lies in \(\gamma P\) for some \(\gamma\in\Gamma\).
Then \(\gamma^{-1}x\in P\cap X=C_0\).
Thus every \(\Gamma\)-orbit in \(X\) meets \(C_0\).
It remains to show that \(C_0\) is compact.

Fix \(v\in\mathcal V_\infty\).
We claim that \(v\notin\overline{C_0}\).
As in the proof of Lemma~\ref{lem:nested-cusp-ellipsoids}, we choose coordinates so that
\[
H_v=\left\{(z,u)\in\mathbb R\times\mathbb R^{d-1}:
2z>\sum_{i=1}^{d-1}u_i^2\right\}.
\]
Let \(D\) and \(f\) be as in Step~1 for this choice of coordinates.
Then
\[
(P\setminus\{v\})\setminus H_v
=
\left\{(z,u)\in\mathbb R\times D:
f(u)\leq z\leq\frac{1}{2}\sum_{i=1}^{d-1}u_i^2
\right\}.
\]
Since \(D\) is compact and \(f\) is continuous, this set is compact.
It contains \(C_0\) and hence also the closure of \(C_0\) in \(\PP(V)\).
In particular, \(v\notin\overline{C_0}\).

By \eqref{eq:boundary-vertices} and the inclusion \(P\subset\overline\Omega\), we have \(P\setminus\Omega=\mathcal V_\infty\).
Since \(v\in\mathcal V_\infty\) was arbitrary, we have \(\overline{C_0}\subset P\cap\Omega\).
As \(X\) is closed in \(\Omega\), \(C_0\) is closed in \(P\cap\Omega\).
Thus \(C_0\) is closed in \(P\).
Since \(P\) is compact, \(C_0\) is a compact subset of \(X\).
\end{proof}

\subsection{Orbit closures and the boundary equality}\label{subsec:completion-main}

We prove an orbit closure criterion for strongly extremal points and use it to complete the proof of Theorem~\ref{thm:main}.

\begin{lemma}[Blayac~{\cite[Lemmas~4.1 and 4.3]{Bla24}}]\label{lem:blayac-boundary}
	Let \(\Omega\subset\PP(V)\) be a properly convex domain.
	Let \(U\subset\partial\Omega\) be a nonempty relatively open set and let \(0<r<R\).
	Then there exists \(x\in U\) such that, for every compact neighborhood \(A\subset U\) of \(x\) in \(\partial\Omega\), we have
	\[
	B_{\overline\Omega}(x,r)
	\subset \Int_{\partial\Omega}\overline B_{\overline\Omega}(A,R).
	\]
\end{lemma}

\begin{proposition}\label{prop:visibility}
	Let \(\Omega\subset\PP(V)\) be a properly convex domain.
	Let \(\Gamma<\Aut(\Omega)\) be a subgroup and let \(L\subset\partial\Omega\) be a closed \(\Gamma\)-invariant set.
	Suppose that there is a compact set \(K_0\subset\Omega\) such that
	\[
	\partial\Omega\setminus L\subset\overline{\Gamma K_0}.
	\]
	Suppose also that there exist points \(q_1,\ldots,q_m\in L\cap\Ext(\overline\Omega)\) such that, for every \(z\in\partial\Omega\), there is an index \(i\in\{1,\ldots,m\}\) satisfying
	\[
	q_i\ne z
	\quad\text{and}\quad
	(z,q_i)\subset\Omega.
	\]
	Then \(L=\partial\Omega\).
\end{proposition}

\begin{proof}
	Let \(\mathcal C_\Omega\) and \(\Sigma\) be as in Section~\ref{subsec:linear-lifts}.
	For each \(i\), let \(u_i\in\Sigma\) be the normalized lift of \(q_i\).
	Fix \(v\in\Sigma\).
	If \(v\in\mathcal C_\Omega\), then \(u_i+v\in\mathcal C_\Omega\) for every \(i\), since \(\mathcal C_\Omega+\overline{\mathcal C_\Omega}\subset\mathcal C_\Omega\).
	Otherwise, \([v]\in\partial\Omega\).
	By hypothesis, we can choose \(i\) such that \(q_i\ne[v]\) and \(([v],q_i)\subset\Omega\).
	Then
	\[
	[u_i+v]\in([v],q_i)\subset\Omega.
	\]
	In either case, there is an index \(i\) such that \(u_i+v\in\mathcal C_\Omega\).

	For \(1\le i\le m\), set
	\[
	U_i=\{v\in\Sigma:u_i+v\in\mathcal C_\Omega\}.
	\]
	The sets \(U_i\) are relatively open in \(\Sigma\) and cover \(\Sigma\).
	Since \(\Sigma\) is compact, we can choose compact sets \(D_i\subset U_i\) that cover \(\Sigma\).
	For each \(i\), the set \(\{[u_i+v]:v\in D_i\}\) is a compact subset of \(\Omega\).
	Since \(K_0\) is compact and \(d_\Omega\) is continuous, we can choose \(R>0\) such that
	\[
	d_\Omega(k,[u_i+v])\le R
	\qquad(k\in K_0,\ v\in D_i,\ 1\le i\le m).
	\]

	Suppose for a contradiction that \(U=\partial\Omega\setminus L\) is nonempty.
	Since \(L\) is closed, \(U\) is relatively open in \(\partial\Omega\).
	We apply Lemma~\ref{lem:blayac-boundary} to \(U\) with radii \(R+1/2\) and \(R+1\).
	Let \(x\in U\) be the resulting point.
	We choose a compact neighborhood \(A\subset U\) of \(x\) in \(\partial\Omega\).
	Then
	\[
	\overline B_{\overline\Omega}(x,R)
	\subset B_{\overline\Omega}(x,R+1/2)
	\subset \Int_{\partial\Omega}\overline B_{\overline\Omega}(A,R+1).
	\]

	Since \(x\in\overline{\Gamma K_0}\), we can choose sequences \((\gamma_n)\) in \(\Gamma\) and \((k_n)\) in \(K_0\) such that \(y_n=\gamma_n k_n\to x\).
	Let \(w_n\in\Sigma\) be the normalized lift of \(k_n\).
	We choose a positive lift \(T_n\) of \(\gamma_n\) such that \(T_nw_n\) is the normalized lift of \(y_n\).
	Since \(K_0\) is compact, the vectors \(w_n\) lie in a compact subset of \(\mathcal C_\Omega\).
	By continuity, the vectors \(T_nw_n\) converge to the normalized lift of \(x\), a nonzero vector in \(\partial\mathcal C_\Omega\).
	By Lemma~\ref{lem:normal}, we may pass to a subsequence, still indexed by \(n\), such that
	\[
	T_n\to T\in\operatorname{End}(V),
	\qquad
	\ker T\cap\Sigma\ne\varnothing.
	\]
	Moreover, \([T]\) is defined on \(\Omega\).

	We choose \(v\in\ker T\cap\Sigma\) and an index \(i\) such that \(v\in D_i\).
	Since \(v\in D_i\subset U_i\), we have \(u_i+v\in\mathcal C_\Omega\).
	Since \(Tv=0\) and \([T]\) is defined on \(\Omega\), we have \(T(u_i+v)=Tu_i\ne0\).
	Both \(\gamma_n q_i\) and \(\gamma_n[u_i+v]\) converge to \([Tu_i]\).
	By invariance of the Hilbert metric,
	\[
	d_\Omega(y_n,\gamma_n[u_i+v])
	=d_\Omega(k_n,[u_i+v])
	\le R.
	\]
	By lower semicontinuity of \(d_{\overline\Omega}\),
	\[
	d_{\overline\Omega}(x,[Tu_i])
	\le \liminf_{n\to\infty}
	d_\Omega(y_n,\gamma_n[u_i+v])
	\le R.
	\]

	We now have
	\[
	[Tu_i]\in\overline B_{\overline\Omega}(x,R)
	\subset\Int_{\partial\Omega}\overline B_{\overline\Omega}(A,R+1).
	\]
	Since \(\gamma_n q_i\to[Tu_i]\) in \(\partial\Omega\), we have \(\gamma_n q_i\in\overline B_{\overline\Omega}(A,R+1)\) for all sufficiently large \(n\).
	Each \(\gamma_n q_i\) is extremal and hence at infinite distance from every other point of \(\overline\Omega\).
	Thus \(\gamma_n q_i\in A\) for all such \(n\).
	Since \(q_i\in L\) and \(L\) is \(\Gamma\)-invariant, we also have \(\gamma_n q_i\in L\), contradicting \(A\cap L=\varnothing\).
\end{proof}

\begin{corollary}\label{thm:compact-core-orbit-closure}
	Let \(\Omega\subset\PP(V)\) be a properly convex domain of dimension at least two.
	Let \(\Gamma<\Aut(\Omega)\) be a subgroup and let \(p\in\partial\Omega\) be strongly extremal.
	Set \(L:=\overline{\Gamma p}\).
	Let \(X\subset\Omega\) be a \(\Gamma\)-invariant subset and let \(C_0\subset X\) be compact.
	Assume that the following conditions hold:
	\begin{enumerate}[label=\textup{(\arabic*)}]
		\item The orbit \(\Gamma p\) contains at least two points.
		\item Every \(\Gamma\)-orbit in \(X\) meets \(C_0\).
		\item \(\partial\Omega\setminus L\subset\overline X\).
	\end{enumerate}
	Then \(L=\partial\Omega\).
\end{corollary}

\begin{proof}
	The set \(L\) is a closed \(\Gamma\)-invariant subset of \(\partial\Omega\).
	Choose distinct points \(p_1,p_2\in\Gamma p\subset L\).
	Since \(\Gamma\) preserves \(\Omega\), both points are strongly extremal and hence belong to \(\Ext(\overline\Omega)\).
	For every \(z\in\partial\Omega\), choose \(i\in\{1,2\}\) such that \(p_i\ne z\).
	By the definition of a strongly extremal point, we have \((z,p_i)\subset\Omega\).

	Since \(X\) is \(\Gamma\)-invariant and \(C_0\) meets every \(\Gamma\)-orbit in \(X\), we have \(X=\Gamma C_0\).
	By condition~\textup{(3)}, we obtain
	\[
	\partial\Omega\setminus L
	\subset\overline X
	=\overline{\Gamma C_0}.
	\]
	By Proposition~\ref{prop:visibility}, we have \(L=\partial\Omega\).
\end{proof}

\begin{corollary}\label{cor:cusp-truncated-full-boundary}
	Let \(\Omega\subset\PP(V)\) be a properly convex domain of dimension at least two.
	Let \(\Gamma<\Aut(\Omega)\) be an irreducible discrete subgroup.
	Assume that \(\Lambda_\Gamma\) contains a strongly extremal point and that the action of \(\Gamma\) on \(\Omega\) admits a cocompact truncation.
	Then \(\Lambda_\Gamma=\partial\Omega\).
\end{corollary}

\begin{proof}
	Choose a strongly extremal point \(p\in\Lambda_\Gamma\).
	Since \(\Lambda_\Gamma\) is closed and \(\Gamma\)-invariant, we have \(\overline{\Gamma p}\subset\Lambda_\Gamma\).
	By Lemma~\ref{lem:limit-set-minimality}, the reverse inclusion holds.
	Thus \(\overline{\Gamma p}=\Lambda_\Gamma\).
	The orbit \(\Gamma p\) contains at least two points.
	Otherwise, the line \(\widehat p\) would be \(\Gamma\)-invariant, contradicting irreducibility.

	Choose a cocompact truncation consisting of \(\mathcal Q\) and \((H_q)_{q\in\mathcal Q}\).
	Set
	\[
	X:=\Omega\setminus\bigcup_{q\in\mathcal Q}H_q.
	\]
	By Definition~\ref{def:compact-cusp-truncation}, \(X\) is \(\Gamma\)-invariant and contains a compact subset meeting every \(\Gamma\)-orbit in \(X\).

	We claim that \(\partial\Omega\setminus\Lambda_\Gamma\subset\overline X\).
	Fix \(x\in\partial\Omega\setminus\Lambda_\Gamma\) and \(o\in\Omega\).
	Suppose that \([y,x)\cap X=\varnothing\) for some \(y\in[o,x)\).
	Each \(H_q\) is open and closed in \(\Omega\setminus X\), since the sets \(H_q\) are pairwise disjoint and open.
	Since \([y,x)\) is a connected subset of \(\Omega\setminus X\), there exists \(q\in\mathcal Q\) such that \([y,x)\subset H_q\).
	By Definition~\ref{def:compact-cusp-truncation}(3), we have
	\[
	x\in\overline{H_q}\cap\partial\Omega
	=\{q\}\subset\Lambda_\Gamma,
	\]
	contradicting \(x\notin\Lambda_\Gamma\).
	Thus \([y,x)\cap X\ne\varnothing\) for every \(y\in[o,x)\).
	It follows that \(x\in\overline X\).
	By Corollary~\ref{thm:compact-core-orbit-closure}, we have \(\Lambda_\Gamma=\partial\Omega\).
\end{proof}

\begin{proof}[Proof of the converse in Theorem~\ref{thm:main}]
	Assume that \(P\) is large and quasiperfect.
	If \(P\) is perfect, then \(\Lambda_\Gamma=\partial\Omega\) by Corollary~\ref{prop:perfect-case}.

	Suppose now that \(P\) is nonperfect.
	By Section~\ref{subsec:coxeter-preliminaries}, \(\Omega\) is properly convex and \(\Gamma\) is an irreducible discrete subgroup of \(\Aut(\Omega)\).
	Since \(P\) is quasiperfect, it has a parabolic vertex.
	Every such vertex is strongly extremal and belongs to \(\Lambda_\Gamma\) by Section~\ref{subsec:cusp-inputs}.
	By Proposition~\ref{prop:cusp-truncation}, the action of \(\Gamma\) on \(\Omega\) admits a cocompact truncation.
	It follows from Corollary~\ref{cor:cusp-truncated-full-boundary} that \(\Lambda_\Gamma=\partial\Omega\).
\end{proof}

\begin{remark}\label{rem:dimension-one}
	The forward implication in Theorem~\ref{thm:main} fails for \(d=1\).
	Let
	\[
	P=\{[t:1]:1\leq t\leq2\}\subset\PP(\mathbb R^2).
	\]
	Equip \(P\) with the Coxeter polytope structure given by
	\[
	\begin{aligned}
		\alpha_1(X,Y)&=Y-X, & v_1&=(-1,1),\\
		\alpha_2(X,Y)&=X-2Y, & v_2&=(1,-1/2).
	\end{aligned}
	\]
	The corresponding reflections are
	\[
	\sigma_1(X,Y)=(Y,X),
	\qquad
	\sigma_2(X,Y)=(2Y,X/2).
	\]
	Since \(c_{12}c_{21}=9/2>4\), \(P\) has negative type.

	Both vertex links are elliptic by convention.
	Thus \(P\) is perfect and hence quasiperfect.
	Since \(m_{12}=\infty\), \(W_P\) is the infinite dihedral group.
	Let \(\Gamma:=\langle\sigma_1,\sigma_2\rangle\) and \(g:=\sigma_2\sigma_1\).
	Then \(\langle g\rangle\) has index two in \(\Gamma\cong W_P\), so \(P\) is not large.

	To determine \(\Omega\), note that every element of \(\Gamma\) has the form \(g^n\) or \(g^n\sigma_2\) for some \(n\in\mathbb Z\).
	Since \(g(X,Y)=(2X,Y/2)\), we have
	\[
	g^n([t:1])=[4^nt:1].
	\]
	For \(1\leq t\leq2\), we have \(\sigma_2([t:1])=[4/t:1]\).
	Hence \(P\cup\sigma_2P=\{[t:1]:1\leq t\leq4\}\), and
	\[
	\begin{aligned}
		\bigcup_{\gamma\in\Gamma}\gamma P
		&=\bigcup_{n\in\mathbb Z}g^n(P\cup\sigma_2P)\\
		&=\bigcup_{n\in\mathbb Z}
		\{[t:1]:4^n\leq t\leq4^{n+1}\}\\
		&=\{[t:1]:t>0\}.
	\end{aligned}
	\]
	This open interval is the Vinberg domain \(\Omega\), with endpoints \([1:0]\) and \([0:1]\).

	The elements \(g\) and \(g^{-1}\) are proximal, with attracting fixed points \([1:0]\) and \([0:1]\), respectively.
	Since \(\Lambda_\Gamma\subset\partial\Omega\), we obtain
	\[
	\Lambda_\Gamma=\{[1:0],[0:1]\}=\partial\Omega.
	\]
\end{remark}

\subsection{Largeness and boundary dynamics}\label{subsec:boundary-dynamics}

An action by homeomorphisms on a compact space is \emph{minimal} if every orbit is dense.
Equivalently, every nonempty closed invariant subset is the whole space.

We adopt the convention of Blayac~\cite[Definition~1.1]{Bla24} without assuming divisibility.
A properly convex domain \(\Omega\) is \emph{rank-one} if \(\partial\Omega\) contains a strongly extremal point.

\begin{corollary}\label{thm:boundary-characterization}
	Let \(P\subset\PP(V)\) be a quasiperfect Coxeter \(d\)-polytope of negative type, where \(d\geq2\).
	Let \(\Gamma\) and \(\Omega\) be its reflection group and Vinberg domain, respectively.
	Let \(\Lambda_\Gamma\) be the proximal limit set of \(\Gamma\) and put \(K=\overline\Omega\).
	The following conditions are equivalent:
	\begin{enumerate}[label=\textup{(\arabic*)}]
		\item \(P\) is large.
		\item \(\Lambda_\Gamma=\partial\Omega\).
		\item The action of \(\Gamma\) on \(\partial\Omega\) is minimal.
		\item \(\Omega\) is rank-one.
		\item \(\StrExt(K)\) is a dense \(G_\delta\) subset of \(\partial\Omega\).
	\end{enumerate}
\end{corollary}

\begin{proof}
	By Theorem~\ref{thm:main}, conditions~\textup{(1)} and~\textup{(2)} are equivalent.

	The group \(\Gamma\) is irreducible by Section~\ref{subsec:coxeter-preliminaries}.
	By Lemma~\ref{lem:limit-set-minimality}, \(\Lambda_\Gamma\) is nonempty and is contained in the closure of every \(\Gamma\)-orbit in \(\partial\Omega\).
	Thus \textup{(2)} implies \textup{(3)}.
	Conversely, assume \textup{(3)}.
	Since \(\Lambda_\Gamma\) is a closed \(\Gamma\)-invariant subset of \(\partial\Omega\), we have \(\Lambda_\Gamma=\partial\Omega\) by minimality.

	Assume \textup{(1)}.
	If \(P\) is perfect, then \(\partial\Omega\) contains a strongly extremal point by Corollary~\ref{prop:perfect-case}.
	Otherwise, \(P\) has a parabolic vertex.
	By Section~\ref{subsec:cusp-inputs}, every such vertex lies in \(\partial\Omega\) and is strongly extremal.
	Thus \textup{(4)} holds.

	Now assume \textup{(4)} and choose a strongly extremal point \(p\in\partial\Omega\).
	Since \(p\) is extremal, we have \(p\in\Lambda_\Gamma\) by Lemma~\ref{lem:extreme-points}.
	If \(P\) is perfect, then we may take \(\mathcal Q=\varnothing\) in Definition~\ref{def:compact-cusp-truncation} because \(\Gamma\backslash\Omega\) is compact.
	Otherwise, a cocompact truncation exists by Proposition~\ref{prop:cusp-truncation}.
	By Corollary~\ref{cor:cusp-truncated-full-boundary}, we have \(\Lambda_\Gamma=\partial\Omega\).

	Since \textup{(2)} implies \textup{(3)}, the orbit \(\Gamma p\) is dense in \(\partial\Omega\).
	Since \(\StrExt(K)\) is \(\Gamma\)-invariant, we have \(\Gamma p\subset\StrExt(K)\).
	Thus \(\StrExt(K)\) is dense in \(\partial\Omega\).
	By Lemma~\ref{lem:boundary-gdelta}, \(\StrExt(K)\) is a \(G_\delta\) subset of \(\partial\Omega\).
	This proves \textup{(5)}.
	The implication \textup{(5)}\(\Rightarrow\)\textup{(4)} is immediate.
\end{proof}

Suppose that the equivalent conditions of Corollary~\ref{thm:boundary-characterization} hold.
Let \(g\in\Gamma\) be proximal.
The attracting fixed points of its conjugates in \(\Gamma\) form the orbit \(\Gamma x_g^+\).
By minimality, this orbit is dense in \(\partial\Omega\).

We conclude by proving Conjecture~7.7 of Fl\'echelles and Hwang~\cite{FH26}.
Let \(P\) be a quasiperfect Coxeter \(d\)-polytope of negative type with Vinberg domain \(\Omega\).
If \(d=1\), then both endpoints of \(\overline\Omega\) are extremal.
Suppose now that \(d\geq2\).
By Section~\ref{subsec:coxeter-preliminaries}, \(P\) is irreducible and \(C_P\) has rank \(d+1\).
By Marquis~\cite[Proposition~2.9]{Mar17}, \(W_P\) is either affine or large.
In the affine case, \(C_P\) is nonsingular and \(W_P\) is of type \(\widetilde A_{|S|-1}\) by Danciger et al.~\cite[Fact~3.17(2b)]{DGKLM25}.
Thus \(|S|=d+1\) and \(W_P\) is of type \(\widetilde A_d\).

Suppose that \(W_P\) is not affine of type \(\widetilde A_d\).
Then \(P\) is large.
By Corollary~\ref{thm:boundary-characterization}, the strongly extremal points of \(\overline\Omega\) form a dense \(G_\delta\) subset of \(\partial\Omega\).
Since every strongly extremal point is extremal, the extremal points of \(\overline\Omega\) are dense in \(\partial\Omega\).

\end{document}